\documentclass[11pt]{article}
\usepackage{graphicx} 
\usepackage{makeidx}
\usepackage{tikz}
\usepackage{float}
\usepackage{todonotes}
\usepackage{dsfont}
\usepackage{mathrsfs}
\usepackage{comment}
\usepackage{indentfirst}
\usepackage{geometry}
\usepackage{centernot}
\newcommand{\notconn}{\centernot\longleftrightarrow}
\usepackage{enumitem}
\setlist{itemsep=1pt,topsep=1pt,parsep=1pt}

\usepackage{mathtools}
\usepackage{amsmath}
\usepackage{amssymb}
\usepackage{amsthm}
\usepackage{dsfont}
\usepackage{hyperref}
\usepackage{graphicx} 

\newtheorem{theorem}{Theorem}
\newtheorem{lemma}{Lemma}
\newtheorem{proposition}{Proposition}
\newtheorem{remark}{Remark}
\makeindex
\title{Non-Intersection of Branching Random Walks\\ in Low Dimensions}
\author{Joelle Ishak}
\date{\today}

\begin{document}

\maketitle
\begin{abstract}
    We study the non-intersection probability between the ranges of two independent infinite branching random walks on $\mathbb{Z}^d$, for $d \in \{5,6,7\}$. We prove that this probability converges to zero when the starting points are macroscopically close to one another. Moreover, we establish polynomial decay estimates for the non-intersection probability.
\end{abstract}    

\section{Introduction}

\subsection{Definition of the model and motivation}

In this paper, we study the non-intersection of two independent branching random walks on~$\mathbb{Z}^d$ for $d=5,6,7$. Before presenting our results, let us first recall key results for simple random walks.
 \smallskip

The  non-intersection of two independent simple random walks is a central theme of probability theory; see, for instance, the monograph of Lawler \cite{lawler1991intersections}. 
To understand the phenomenology behind the various results, recall that a transient simple random walk behaves like a two-dimensional object: by the time it exits a Euclidean ball of radius $n$, it has typically visited of order $n^2$ sites.
Therefore, two independent simple random walks started close to one another are unlikely to avoid each other in dimensions below four, whereas in dimensions five and higher, they may never intersect.
The critical dimension for this intersection problem is thus  $d=4$.

More precisely, let $\mathcal{S} $ and $\widetilde{\mathcal{S}}$ be two independent simple random walks on $\mathbb{Z}^d$ started from the origin, with respective laws $\mathbf{P}$ and $\widetilde{\mathbf{P}}$.
For $0\leq a\leq b\leq\infty$, we denote by
$\mathcal{S}[a,b]$ and $\widetilde{\mathcal{S}}[a,b]$
the sets of sites visited by $\mathcal{S}$ and
$\widetilde{\mathcal{S}}$, respectively, between times
$a$ and $b$.
Classical results of Lawler and of Lawler and Puckette
\cite{lawler1991intersections,LAWLER_PUCKETTE_2000}
show that
\begin{equation*}
    \mathbf{P} \otimes \widetilde{\mathbf{P}}\big(\mathcal{S}[0,n] \cap \widetilde{\mathcal{S}}[1,n] = \emptyset\big)
    \begin{cases}
         \asymp n^{-\xi_d} & d=2,3,\\
        \asymp (\log n)^{-1/2} & d=4,\\
        \rightarrow p_d>0 & d\geq 5,
    \end{cases}
\end{equation*}
where $\xi_d$ is the intersection exponent of two independent Brownian motions in dimensions $d=2,3$, and  $f\asymp g$ means that there
exist two positive constants $c_1,c_2$ such that
$c_1g\leq f\leq c_2g$.
Moreover, throughout the paper, we write $f\lesssim g$ if only the upper bound holds.

In the subcritical regime $d<4$, Lawler \cite{cuttime}, in his work on cut times for simple random walks, established estimates for the non-intersection probability between two independent simple random walks.
For $x \in \mathbb{Z}^d$, we write  $\mathcal{S}_x = x + \mathcal{S}$ and
$\widetilde{\mathcal{S}}_x=x+\widetilde{\mathcal{S}}$
for the corresponding random walks started from $x$.
As a consequence of Lemma 2.5 in \cite{cuttime}, combined with standard exit-time results, we have the following: for $d=2,3$, there exist constants $c,p>0$ such that, for every sufficiently small $\varepsilon >0$,
\begin{equation*}
    \limsup_{n \rightarrow \infty} \mathbf{E}\Bigl[\sup_{|x| \leq \varepsilon \sqrt{n}} \widetilde{\mathbf{P}} \Bigl( \widetilde{\mathcal{S}}_x[0,n] \cap \mathcal{S}[0,n] = \emptyset\Bigr)\Bigr]\leq c\varepsilon^p,
\end{equation*}
Lawler's proof relies on a multiscale argument, in which the strong Markov property allows one to obtain uniform intersection estimates and iterate them over successive spatial scales.

Let us also mention that intersection problems are closely related to the study of the capacity of random sets.
For a process $X$ taking values in $\mathbb{Z}^d$ and a set $A\subset\mathbb{Z}^d$,
we write $X\longleftrightarrow A$ if $X$ visits $A$, and $X\notconn A$ otherwise.
For $d \geq 3$, the capacity of a finite subset $A \subset \mathbb{Z}^d$ is given by
\begin{equation}\label{discretecap}
    \mathrm{Cap}(A)= \lim_{|x| \rightarrow \infty}\frac{\mathbf{P}\left(\mathcal{S}_x \longleftrightarrow A\right)}{g(x)},
\end{equation}
where $g$ denotes the Green's function of a simple random walk.

\smallskip
Let us now define our model.
A critical branching random walk is defined as follows. 
We begin with a critical Galton–Watson tree $\mathcal{T}^c$ with offspring distribution $\mu$, i.e., an ordered rooted tree in which each node has a random number of children distributed according to $\mu$, with mean one. 
For each edge, we independently assign a random variable distributed according to $\theta$, a probability measure on $\mathbb{Z}^d$, which represents the jump associated with that edge. 
For any $u \in \mathcal{T}^c$, we define $V^c(u)$ as the sum of the random variables along the edges of the unique geodesic path connecting $u$ to the root. 
The collection $\left(V^c(u)\right)_{u \in \mathcal{T}^c}$ is called a critical branching random walk indexed by $\mathcal{T}^c$.
This model was introduced by Kesten \cite{Kesten1986}. 
Later on, as a tool for studying critical branching random walks, infinite versions were introduced by Le Gall and Lin~\cite{LeGall_Lin_2016} and Zhu~\cite{zhu3}.

\begin{figure}[h]
\centering
\begin{tikzpicture}[
    scale=1.6, 
    every node/.style={font=\small},
    dot/.style={circle, fill=black, inner sep=1.5pt}
]
    \node[dot, label=below:{$u_0 = \phi_0$}] (u0) at (0,0) {};
    \node[dot, label=below:{$u_5=\phi_1$}] (u5) at (2,0) {};  
    \draw[thick] (u0) -- (u5);
    \draw[thick] (u5) -- (3.5,0);
    \draw[thick, dashed] (3.5,0) -- (4.2,0); 
    \draw[thick] (u0) -- (-0.4,0.8) node[dot, label=right:{$u_1$}] {};
    \node[dot, label=right:{$u_2$}] (u2) at (0.4,0.8) {};
    \draw[thick] (u0) -- (u2);
    \draw[thick] (u2) -- (0.1,1.6) node[dot, label=right:{$u_3$}] {};
    \draw[thick] (u2) -- (0.7,1.6) node[dot, label=right:{$u_4$}] {};
    \draw[thick] (u5) -- (1.6,0.8) node[dot, label=right:{$u_6$}] {};
    \draw[thick] (u5) -- (2.4,0.8) node[dot, label=right:{$u_7$}]{};
    \node at (0.3,0.3) {$\widehat{\mu}$};
    \node at (2.3,0.3) {$\widehat{\mu}$};
    \node at (0.7,1.05) {$\mu$};

\end{tikzpicture}
\caption{The infinite tree $\mathcal{T}^{\infty}$ and the labeling of its vertices.
The offspring distribution of the spine vertices $\phi_i$ is $\hat{\mu}$ and it is $\mu$ for other vertices.}
\label{inftree}
\end{figure}
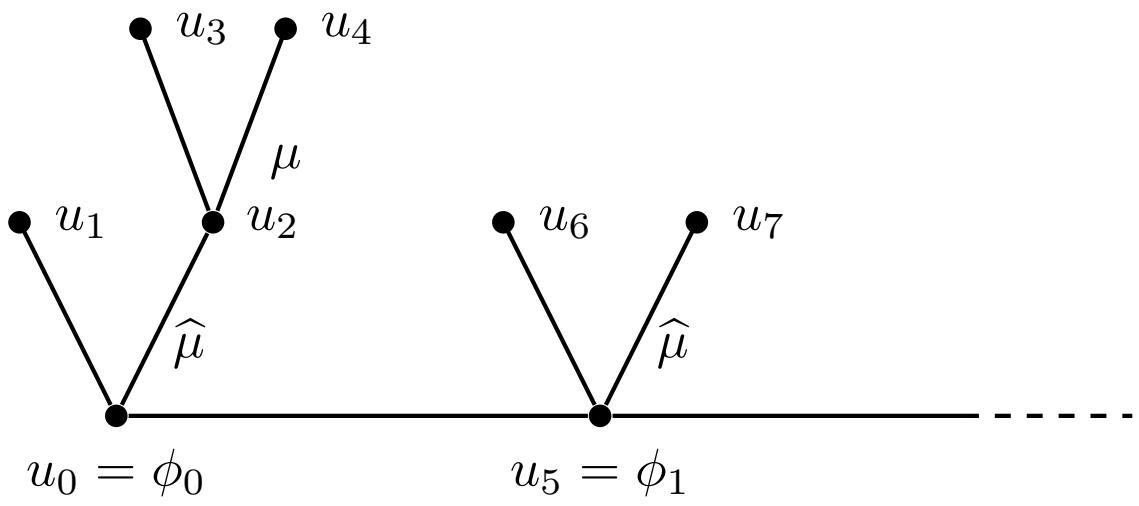

Let us define an infinite branching random walk, which is a random walk indexed by an infinite Kesten Galton-Watson tree.
Consider an infinite sequence of spine vertices $(\phi_i)_{i \geq 0}$. For each $i \geq 0$, the vertex~$\phi_i$ has $k$ children with probability $\widehat{\mu}(k)=\sum_{j=k+1}^{\infty} \mu(j)$. 
To each child, we attach an independent copy of $\mathcal{T}^c$. 
We denote by $\mathcal{T}^{\infty}$ the resulting tree, called Kesten tree.
We enumerate the vertices of $\mathcal{T}^{\infty}$ according to the lexicographical order (equivalently, depth-first order), and denote the resulting sequence by $(u_k)_{k \geq 0}$; see Figure \ref{inftree} for an illustration. 
An infinite branching random walk is then defined as a random walk indexed by $\mathcal{T}^{\infty}$, and we denote it by $\left(V(u)\right)_{u \in \mathcal{T}^{\infty}}$.

In the present work, we assume that the critical offspring distribution $\mu$ has a finite and positive variance $\sigma^2$.
We also assume that $\theta$ is symmetric, has finite support, and is not supported by any proper subgroup of $\mathbb{Z}^d$.
By abuse of notation, we will often use $\mathcal{T}^{\infty}$ to denote both the tree and the associated branching random walk; we write $\mathcal{T}^{\infty}_x = x +\mathcal{T}^{\infty}$ for a branching random walk started from~$x$.
We also write $\mathcal{T}^{\infty}[i,j]:=\{ V(u_k):i \leq k \leq j\}$.

\smallskip 
In their work on the study of the capacity of the range of a branching random walk in the subcritical regime, Bai and Hu \cite{baihu} studied a non-intersection problem between a simple random walk and a branching random walk. 
Heuristically, an infinite branching random walk behaves
like a four-dimensional object: its first $n$ vertices
are typically contained in a ball of radius $n^{1/4}$, which we call the macroscopic scale.
The critical dimension for this intersection is therefore $d=6$.
Following Lawler's multiscale strategy, they first established a polynomial decay estimate for the non-intersection probability when the starting points are sufficiently close to one another.
More precisely, as a consequence of Lemma 4.13 in \cite{baihu}, for $d=3,4,5$, there exist constants $c,p>0$ such that, for every sufficiently small $\varepsilon>0$,
\begin{equation*}
    \limsup_{n \rightarrow \infty} \mathbf{E}\Bigl[\sup_{|x| \leq \varepsilon n^{1/4}} \widetilde{\mathbf{P}} \Bigl(\widetilde{\mathcal{S}}_x \notconn  \mathcal{T}^{\infty}_0[0,n] \Bigr)\Bigr]\leq c\varepsilon^p,
\end{equation*}
where $\widetilde{\mathcal{S}}_x $ is a simple random walk started from $x$, independent of $\mathcal{T}^\infty$.

They then extended this estimate to starting points lying in a macroscopic neighborhood of the entire range of a branching random walk. 
More precisely, by Theorem 4.1 in \cite{baihu}, for $d=3,4,5$ and any $\rho>1$, we have
\begin{equation*}
    \lim_{\varepsilon\rightarrow 0^+} \limsup_{n\rightarrow\infty} \mathbf{E}\Bigl[\sup_{d(x,\mathcal{T}_0^\infty[0,n])<\varepsilon n^{1/4}}
    \widetilde{\mathbf{P}}\Bigl(\widetilde{\mathcal{S}}_x\notconn\mathcal{T}^\infty_0[0,\rho n]\Bigr)\Bigr]=0,
\end{equation*}
where for any $x \in \mathbb{R}^d$ and any nonempty set $ A \subset \mathbb{R}^d$, we denote by $d(x,A):=\inf_{y \in A}|x-y|$ the distance between $x$ and $A$.

\subsection{Main results}
Motivated by the above results, we study the corresponding non-intersection problem when both processes are infinite branching random walks.
The critical dimension for the intersection of two
independent infinite branching random walks is thus $d=8$, which has been studied by Baran \cite{baran}. 

\smallskip
In the present work, we focus on the subcritical dimensions $d \in\{5,6,7\}$.
Our first result concerns the non-intersection probability of two independent infinite branching random walks in the subcritical regime, whose starting points are macroscopically close to one another.

Throughout, we consider two independent infinite branching random walks $\mathcal{T}^{\infty}$ and $\widetilde{\mathcal{T}}^{\infty}$ in~$\mathbb{Z}^d$, with respective laws $\mathbf{P}$ and $\widetilde{\mathbf{P}}$.
For a portion $X[a,b]$ of a process $X$, we also write $X[a,b]\longleftrightarrow A$
if $X[a,b]\cap A\neq\emptyset$, and
$X[a,b]\notconn A$ otherwise.

\begin{theorem}\label{thm1}
     Let $d \in \{5,6,7\}$. There exist $c,p>0$ such that, for every sufficiently small $\varepsilon >0$,
     \begin{equation}
         \limsup_{n \rightarrow \infty} \mathbf{E}\bigg[\sup_{|x| \leq \varepsilon n^{1/4}} \widetilde{\mathbf{P}} \left( \widetilde{\mathcal{T}}^{\infty}_x[0,n] \notconn  \mathcal{T}^{\infty}_0[0,n] \right)\bigg]\leq c\varepsilon^p.
     \end{equation}
\end{theorem}

We next extend this result by allowing the starting point of one branching random walk to lie in a macroscopic neighborhood of the entire range of the other.

\begin{theorem}\label{maininfty}
    Let $d \in \{5,6,7\}$ and $\rho>1$. For any $p>0$, there exists $q>0$ such that, for every sufficiently small $\varepsilon >0$,
\begin{equation}
    \limsup_{n \rightarrow \infty}  \mathbf{P}\bigg(\underset{d(y,\mathcal{T}^{\infty}_0[0,n])\leq \varepsilon n^{1/4} }{\sup} \widetilde{\mathbf{P}}\left(\widetilde{\mathcal{T}}^{\infty}_y[0,n] \notconn\mathcal{T}^{\infty}_0[0,\rho\, n] \right)> \varepsilon^{q}\bigg)\leq \varepsilon^p.
\end{equation}
In particular, there exist constants $c, \beta>0$ such that, for every sufficiently small $\varepsilon>0$,
\begin{equation}
     \limsup_{n \rightarrow \infty}  \mathbf{E}\biggl[\underset{d(y,\mathcal{T}^{\infty}_0[0,n])\leq \varepsilon n^{1/4} }{\sup} \widetilde{\mathbf{P}}\left(\widetilde{\mathcal{T}}^{\infty}_y[0,n] \notconn\mathcal{T}^{\infty}_0[0,\rho\, n] \right)\biggr]\leq c \varepsilon^\beta.
    \end{equation}
\end{theorem}



We explain the main ideas behind the proofs of
Theorems~\ref{thm1} and~\ref{maininfty} and outline
the proof strategy in Section~\ref{heuristics}.

\smallskip
As for random walks, the intersection problems for branching random walks are closely related to the study of the \textit{branching capacity} of random sets.
Let $A \subset \mathbb{Z}^d$ be a non-empty finite set, and let $d \geq 5$. 
The following limit exists and is called the branching capacity of $A$, as defined by Zhu \cite{Zhu1}:  
\begin{equation}\label{bcap}
    \mathrm{BCap}(A):= \lim_{|x| \rightarrow \infty}\frac{\mathbf{P}\left(\mathcal{T}^c_x\longleftrightarrow A \right)}{g(x)}.
\end{equation}
Let us mention that if the starting point of one branching random walk is sufficiently far from the range of the other, then the intersection probability can be estimated using Zhu's branching-capacity results; see Equation~\eqref{zhu2} below. 
The difficulty in Theorem~\ref{maininfty} is that the two branching random walks start at a very small distance from one another. 
In this regime, the available branching-capacity techniques no longer apply directly, and no analogous estimate is currently known.


\subsection{Organization of the paper}
In Section \ref{section2}, we recall preliminary results on hitting
probabilities and branching capacity, and establish a tightness result for the normalized branching capacity of the range of an infinite branching random walk.

Section \ref{section3} is devoted to the proofs of our main results.
In Section~\ref{heuristics}, we present the key ideas of the proofs. 
In Section \ref{section3.1}, we establish Theorem~\ref{thm1} using a multiscale argument and a localization estimate.
In Section~\ref{invariant-tree}, we introduce the invariant infinite branching random walk and establish the associated non-intersection estimates.
Finally, in Section~\ref{Proof_of_thm2},
we prove Theorem~\ref{maininfty}.

\section{Preliminaries: hitting probabilities and branching capacity}\label{section2}

Let $d\geq 5$. We denote by $g_{\rm br}(x):=\textbf{E}\big[\sum_{u \in \mathcal{T}^\infty_0}\mathds{1}_{V(u)=x}\big]$ the Green's function of an infinite branching random walk.
This Green's function is known to satisfy
\begin{equation*}
    g_{\rm br}(x) \asymp g_{d-4}(x) \coloneq \frac{1}{1+\|x\|^{d-4}};
\end{equation*}
see \cite[Equation~(2.3)]{ASlocaltime}.

Let us start with Theorem 1.3 in \cite{Zhu1} and Theorem 6.1 in~\cite{zhu2}, which establish the following.
For any finite set $K \subset \mathbb{Z}^d$ containing the origin, and any $x \in \mathbb{Z}^d$ such that $\|x\| \geq 2\,\mathrm{diam}(K)$, we have
\begin{equation}\label{quantitative bcap}
\mathbf{P}\left(\mathcal{T}^{c}_x \longleftrightarrow K  \right)
    \asymp g(x)\cdot \mathrm{BCap}(K)
\end{equation} 
\begin{equation}\label{zhu2}
    \mathbf{P}\left(\mathcal{T}^{\infty}_x \longleftrightarrow K \right)
    \asymp g_{d-4}(x)\cdot \mathrm{BCap}(K).
\end{equation}

Moreover, an approximate variational characterization of the branching capacity was obtained in \cite{ASlocaltime} (Corollary 1.4): for any finite nonempty set $K \subset \mathbb{Z}^d$,
\begin{equation}\label{varbcap}
    \mathrm{BCap}(K)\asymp\bigg[\inf_{\nu \in \mathcal{M}_1(K)}
    \sum_{x,y \in K}g_{d-4}(x-y)\,\nu(x)\nu(y)\bigg]^{-1},
\end{equation}
where $\mathcal{M}_1(K)$ denotes the set of probability measures on~$K$.
In particular, by choosing the uniform measure on $K$, we obtain the following lower bound
\begin{equation}\label{lowerboundbcap}
    \mathrm{BCap}(K)\geq c_0 \cdot  \frac{(\#K)^2}{\sum_{x,y \in K}g_{d-4}(x-y)} \,.
\end{equation}

Let us recall an estimate for the branching random walk, see Equation~(4.21) in \cite{baihu}. 
For every $q>4$, there exists a constant $c_q >0$ such that for all $n \ge 1$,
\begin{equation}\label{maxBRW}
    \mathbf{E}\Bigl[\max_{0 \leq i \leq n} |V({u_i})|^q \Bigr]
    \le c_q\, n^{q/4} \,.
\end{equation}
We now establish a tightness result for the branching capacity of the range of an infinite branching random walk.
\begin{proposition}\label{bcap-tight}
    Let $d=5,6,7$. 
    The sequence
    $
    \left(\frac{\mathrm{BCap}(\mathcal{T}^\infty_0[0,n]) }{n^{(d-4)/4}}\right)_{n \geq 1}
    $
    is tight in $(0,\infty)$.
\end{proposition}

\begin{proof}
Let us first establish an upper bound. 
We start by calculating the first moment of the branching capacity of the range.
We have
\begin{equation*}
    \begin{split}
        \mathbf{E}\left[\mathrm{BCap}(\mathcal{T}^\infty_0[0,n])\right]&=\mathbf{E}\Big[\mathrm{BCap}(\mathcal{T}^\infty_0[0,n])\mathds{1}_{\underset{0 \leq i \leq n}{\max}|V(u_i)|<n^{1/4}}\Big]+\mathbf{E}\Big[\mathrm{BCap}(\mathcal{T}^\infty_0[0,n])\mathds{1}_{\underset{0 \leq i \leq n}{\max}|V(u_i)|\geq n^{1/4}}\Big]\\
        & \leq \mathrm{BCap}\big(B(0,n^{1/4})\big)+\sum_{k \geq 1}\mathbf{E}\Big[\mathrm{BCap}(\mathcal{T}^\infty_0[0,n])\mathds{1}_{kn^{1/4} \leq \underset{0 \leq i \leq n}{\max}|V(u_i)|<(k+1) n^{1/4}}\Big].
    \end{split}
\end{equation*}
Using Theorem 1.4 in \cite{Zhu1}, we have that
\begin{equation*}
    \mathrm{BCap}\big(B(0,n^{1/4})\big)\lesssim n^{(d-4)/4}.
\end{equation*}
On the other hand, using \eqref{maxBRW}, we get that for every $q>4$,
 \begin{equation*}
     \begin{split}
         \mathbf{E}\Big[\mathrm{BCap}(\mathcal{T}^\infty_0[0,n])\mathds{1}_{kn^{1/4} \leq \underset{0 \leq i \leq n}{\max}|V(u_i)|<(k+1) n^{1/4}}\Big]&\lesssim \big((k+1)n^{1/4}\big)^{d-4}\mathbf{P}\big(\underset{0 \leq i \leq n}{\max}|V(u_i)|\geq kn^{1/4}\big)\\
         & \lesssim n^{(d-4)/4} k^{d-4-q} \,,
     \end{split}
 \end{equation*}
 and note that $\sum_{k\geq 1} k^{d-4-q} <+\infty$ since $d<8$ and $q>4$. 
 We therefore end up with
 \begin{equation*}
     \mathbf{E}\bigl[\mathrm{BCap}(\mathcal{T}^\infty_0[0,n])\bigr] \lesssim n^{(d-4)/4}.
 \end{equation*}
The upper tightness bound thus follows from Markov's inequality.

\smallskip
We now turn to the lower bound.
Using the bound \eqref{lowerboundbcap},
\begin{equation*}
    \mathrm{BCap}\left(\mathcal{T}^{\infty}_0[0,n]\right)\geq c_0 \, \frac{(\#\mathcal{T}^{\infty}_0[0,n])^2}{\sum_{x,y \in \mathcal{T}^{\infty}_0[0,n]}g_{d-4}(x-y)}
\end{equation*}
Since $d\geq 5$, we can use Theorem 1 in \cite{LeGall_Lin_2016} and get that there exists $\delta_1>0$ such that
\begin{equation*}
    \mathbf{P}\left(\#\mathcal{T}^{\infty}_0[0,n]< \delta_1 \, n\right)< \frac{\varepsilon}{2} \,.
\end{equation*}
We now deal with the sum $\sum_{x,y \in \mathcal{T}^{\infty}[0,n]}g_{d-4}(x-y)$, thanks to the following lemma, proven afterwards.
\begin{lemma}\label{green}
Let $d\in\{5,6,7\}$. For every $\varepsilon>0$, there exists a constant $C=C_\varepsilon>0$ such that, for every $n\geq1$,
\begin{equation*}
\mathbf{P}\Big(\sum_{x,y\in\mathcal{T}^\infty_0[0,n]} g_{d-4}(x-y)>Cn^{(12-d)/4}\Big)<\varepsilon/2.
\end{equation*}
\end{lemma}

Combining the last two inequalities, we get that for any $\varepsilon >0$ there exists $\delta >0$ such that
\begin{equation*}
\mathbf{P}\left(\mathrm{BCap}(\mathcal{T}^\infty_0[0,n])< \delta n^{(d-4)/4}\right)< \varepsilon \,,
\end{equation*}
which concludes the proof.
\end{proof}

\begin{proof}[Proof of Lemma~\ref{green}]
The argument follows the strategy of Lemma~4.5 in
\cite{baihu}; see also Lemma~4.4 in
\cite{bai2022capacity}.
Let us introduce
\begin{equation*}
    H_n:=\max_{0\leq i\leq n}d(\varnothing,u_i).
\end{equation*}
By the invariance principle for the height process of the infinite Galton–Watson tree (see \cite[Theorem~1.8]{Legall-randomtrees}), the sequence $(H_n/\sqrt n)_{n\geq1}$
is tight. 
Consequently, for every $\varepsilon>0$, there exists
$A>0$ such that, for all $n\geq1$,
\begin{equation*}
    \mathbf{P}(H_n>A\sqrt n)<\varepsilon/4 .
\end{equation*}

Denoting $B_{n}:=\left\{H_n>A\sqrt n\right\}$, for every $C>0$, we have
\begin{equation*}
    \mathbf{P}\Big(
        \sum_{x,y\in \mathcal{T}^\infty_0[0,n]} g_{d-4}(x-y) > C \, n^{(12-d)/4}
    \Big)
    \leq \varepsilon/2+ \mathbf{P}\Big(\sum_{x,y\in \mathcal{T}^\infty_0[0,n]} g_{d-4}(x-y)> C \, n^{(12-d)/4},\,B_{n}^{c}\Big).
\end{equation*}
By Markov's inequality,
\begin{equation}
\label{markov-green}
\mathbf{P}\Big( \sum_{x,y\in \mathcal{T}^\infty_0[0,n]} g_{d-4}(x-y)> C \, n^{(12-d)/4},\,B_{n}^{c}
    \Big)\leq
    \frac{1}{C\, n^{(12-d)/4}}
    \mathbf{E}\Big[ \sum_{x,y\in \mathcal{T}^\infty_0[0,n]} g_{d-4}(x-y) \, \mathbf{1}_{B_{n}^{c}} \Big].
\end{equation}

By definition of the Green kernel $g_{d-4}$, we have
\begin{equation}
\label{green-indexed-sum}
    \sum_{x,y\in\mathcal{T}^\infty_0[0,n]} g_{d-4}(x-y)
    \leq\sum_{i,j=0}^{n}\frac{1}{ 1+\|V(u_i)-V(u_j)\|^{d-4}}.
\end{equation}
Conditionally on $\mathcal{T}^\infty_0$, the difference $V(u_i)-V(u_j)$ has the same distribution as $S_{d(u_i,u_j)}$, where $(S_k)_{k\geq0}$ is the random walk with jump distribution~$\theta$. 
Thus, the local central limit theorem gives
\begin{equation}
\label{negative-moment}
    \mathbf{E}\Big[ \frac{1}{ 1+\|V(u_i)-V(u_j)\|^{d-4}}\;\Big|\;\mathcal{T}^\infty_0
    \Big] \leq\frac{C_1}{1+d(u_i,u_j)^{(d-4)/2}}.
\end{equation}
Then
\begin{equation*}
 \begin{split}
     \mathbf{E}\Big[&\sum_{x,y\in \mathcal{T}^\infty[0,n]} g_{d-4}(x-y) \, \mathds{1}_{B_n^c} \Big]
      \leq C_1 \, \mathbf{E}\Big[\sum_{i,j=0}^n \frac{1}{1+d(u_i,u_j)^{(d-4)/2}}\, \mathds{1}_{B_n^c}\Big]\\
     & \leq C_1 \sum_{k=0}^{\sqrt{n}}\mathbf{E}\left[ \#\{ (i,j)\in\{0,\ldots,n\}^2:d(u_i,u_j)=k\}\, \mathds{1}_{B_n^c}\right]\, \frac{1}{1+k^{(d-4)/2}} + \frac{C_1 n^2}{\left(1+\sqrt{n}\right)^{(d-4)/2}}.
 \end{split}
\end{equation*}
A decomposition according to whether the most recent common ancestor of $u_i$ and $u_j$ belongs to the spine gives the following bound (see the proof of Lemma~2.6 in \cite{bai2022capacity} for more details):
\begin{equation}
\label{genealogical-bound}
    \mathbf{E}\left[ \#\{ (i,j)\in\{0,\ldots,n\}^2:d(u_i,u_j)=k\}\, \mathds{1}_{B_n^c}\right]
    \leq
    C_A\left((k+1)^2\sqrt n
        + (k+1)n\right).
\end{equation}
It thus follows from \eqref{green-indexed-sum}, \eqref{negative-moment}, and~\eqref{genealogical-bound} that
\begin{equation*}
    \mathbf{E}\Big[\sum_{x,y\in \mathcal{T}^\infty_0[0,n]} g_{d-4}(x-y)\mathbf{1}_{B_{n}^{c}}\Big] \leq C_{A}\, n^{(12-d)/4}.
\end{equation*}

Plugged into~\eqref{markov-green}, we finally obtain
\begin{equation*}
    \mathbf{P}\Big(
        \sum_{x,y\in \mathcal{T}^\infty_0[0,n]} g_{d-4}(x-y)>C \, n^{(12-d)/4}
    \Big)
    \leq
    \varepsilon/2+\frac{C_A}{C}.
\end{equation*}
Therefore, choosing $C>\frac{4C_{A}}{\varepsilon}$ completes the proof.
\end{proof}

\section{Non-intersection probability: proof of Theorems \ref{thm1} and \ref{maininfty}}
\label{section3}
\subsection{Heuristics and plan of the proofs}\label{heuristics}
The proof follows the general strategy
introduced by Lawler for intersections of simple random walks and further developed by Bai and Hu for intersections between a simple random walk and an infinite branching random walk. However, it requires the development of new ideas that we now sketch.

\paragraph*{Proof of Theorem~\ref{thm1}.}
The approach goes through a multiscale argument. We consider a large ball of radius $n$ and introduce a sequence of geometrically increasing radii, defining a sequence of scales from $\varepsilon n$ to $n$.
At each spatial scale, we select a piece of each branching
random walk and seek a lower bound on the probability that
these two pieces intersect.
If we are able to obtain a uniform positive lower bound
at sufficiently many scales, then, since the number of scales is of order $\log(1/\varepsilon)$, we expect to obtain an upper bound on the non-intersection probability that decays polynomially in $\varepsilon$.

The main difficulty lies in the choice of these pieces.
Indeed, both objects are branching random walks, so neither
range has a directly exploitable Markovian structure.
To carry out the multiscale argument, we need a Markovian
structure for one branching random walk, allowing us to
apply the intersection estimates uniformly over the possible
starting points at each scale, and a suitable conditional
independence property for the other, allowing us to control
the number of scales at which these estimates hold.

We overcome this difficulty by using two different decompositions. 
We split $\widetilde{\mathcal{T}}^\infty$ into forests by
cutting its spine at the successive exit times from the
concentric balls.
Since the spatial positions of the spine vertices form a random walk, we can exploit the strong Markov property along the spine.

For $\mathcal{T}^\infty$, we use the decomposition introduced by Bai and Hu in \cite{baihu}, based on optional lines.
The optional line associated with a ball consists of the
vertices that are the first along their respective ancestral
lines to leave the ball.
At each scale, we select a portion of the branching random
walk starting from a vertex of the optional line of the
smaller ball and ending at the first vertex, in lexicographical order, to leave the larger ball.
This decomposition allows us to establish intersection
estimates conditionally on the exploration up to the
optional line of the smaller ball.

\smallskip
The proof of Theorem~\ref{thm1} is divided into four steps.

\begin{enumerate}
    \item We first establish in Lemma \ref{lemma2} a lower bound on the intersection
    probability at a fixed spatial scale, relying on the
    hitting probability estimates and the tightness result
    for the normalized branching capacity established in
    Proposition \ref{bcap-tight}.

    \item We then establish in Lemma \ref{lemma3} a conditional version of this
    estimate, using the decomposition at optional lines.

    \item The strong Markov property along the spine, together with the conditional estimates provided by the second decomposition allows us to obtain polynomial decay estimates for the non-intersection probability at spatial exit times; see Lemma \ref{lemma4-decay}.

    \item Finally, using a localization argument, we transfer these estimates to deterministic exploration times and deduce Theorem~\ref{thm1}; see Lemma \ref{decaylemma}.
\end{enumerate}

\paragraph*{Proof of Theorem \ref{maininfty}.}
The additional difficulty is that the non-intersection
estimates are established for starting points close to the
origin, whereas we now need to control these probabilities
uniformly in a neighborhood of the entire range.

The idea is to divide the range into smaller pieces, so that
any point close to the range is necessarily close to at least one of these pieces.
If the spatial exploration of the branching random walk had
stationary increments, we could translate each of these pieces to the origin, apply the non-intersection estimates, and conclude by a union bound.

However, the infinite branching random walk does not satisfy
this stationary increment property.
To this end, we introduce in Section \ref{invariant-tree} an invariant infinite branching
random walk whose spatial exploration has stationary
increments.
This property allows us to translate different portions
of its range to the origin and motivates the study of an analogue of Theorem~\ref{thm1} for the invariant infinite branching random walk.

We first establish this analogue in dimension~$7$; see Lemma \ref{decaytreeinv}.
We then extend these estimates uniformly to a macroscopic
neighborhood of its range, as stated in Equation~\eqref{maininftyinv}, and obtain the corresponding
results in dimensions $d=5,6$ by projection.
This establishes the analogue of Theorem~\ref{maininfty}
for the invariant tree.
Finally, we use a coupling argument between the infinite tree and the invariant tree to conclude the proof
for the original infinite branching random walk, and thereby
completing the proof of Theorem~\ref{maininfty}.

\subsection{Proof of Theorem \ref{thm1}}\label{section3.1}

In what follows, we denote by $\widetilde{\tau}_n$ the first exit time of the spine of $\widetilde{\mathcal{T}}^{\infty}$ from the ball of radius~$n$, and we let $\ell_n$ be the first time that $\mathcal{T}^{\infty}$, in lexicographical order, exits from the ball centered at the origin of radius~$n$.
We also denote by $\widetilde{\mathcal{F}}^{\infty}_x[a,b]$ the set of spatial positions occupied by the spine vertices $\phi_i$, with $i\in[a,b]$, and by the trees attached to these vertices.

\subsubsection{One-scale estimates}

We first establish two auxiliary estimates that
will allow us to apply a multiscale argument.
The first shows that two independent infinite
branching random walks started sufficiently
close to one another will intersect with
non-negligible probability.

\begin{lemma}\label{lemma2}
   Let $d\in\{5,6,7\}$. 
   For any $\varepsilon>0$, there exists $\delta =\delta(\varepsilon)>0$ such that for all large $n$,
    \begin{equation} \label{intersection-positiveproba}
    \mathbf{P}\left(\inf_{|x|\leq n }\widetilde{\mathbf{P}}\Big(\widetilde{\mathcal{T}}^{\infty}_x \longleftrightarrow\mathcal{T}^{\infty}_0[0,\ell_n] \Big)>\delta  \right)>1-\varepsilon.
    \end{equation}
\end{lemma}     
\begin{proof}
     Recall that $\widetilde{\tau}_n$ is the first time the spine of $\widetilde{\mathcal{T}}^{\infty}$ exits from the ball centered at the origin of radius $n$. We can see that
\begin{equation*}
    \begin{split}
        \widetilde{\mathbf{P}}\left(\widetilde{\mathcal{T}}^{\infty}_x \longleftrightarrow\mathcal{T}^{\infty}_0[0,\ell_n] \right) 
        & \geq \widetilde{\mathbf{P}}\left(\widetilde{\mathcal{F}}^{\infty}_x[\widetilde{\tau}_{4n},\infty) \longleftrightarrow\mathcal{T}^{\infty}_0[0,\ell_n) \right)\\
        & \geq \inf_{y \in \partial B(0,4n) }  \widetilde{\mathbf{P}}\left(\widetilde{\mathcal{T}}^{\infty}_y \longleftrightarrow\mathcal{T}^{\infty}_0[0,\ell_n) \right),
    \end{split}
\end{equation*}
where the last inequality follows from the strong Markov property along the spine of $\widetilde{\mathcal T}^{\infty}$. Here, $\partial B(0,r)$ denotes the outer boundary of the ball $B(0,r)$.
By \eqref{zhu2}, for any $y \in \partial B(0,4n) $, there exists $c_1>0$ such that
\begin{equation*}
    \begin{split}
        \widetilde{\mathbf{P}}\left(\widetilde{\mathcal{T}}^{\infty}_y \longleftrightarrow\mathcal{T}^{\infty}_0[0,\ell_n)\right) & \geq c_1\, g_{d-4}(y) \,  \mathrm{BCap}(\mathcal{T}^{\infty}_0[0,\ell_n)).
    \end{split}
\end{equation*}
    Now, it suffices to prove the following: For $d=5,6,7$, for any $\varepsilon >0$, there exists $\delta>0$ such that for all large $n$,
    \begin{equation}\label{main3}
        \mathbf{P}\left(\mathrm{BCap}(\mathcal{T}^{\infty}_0[0,\ell_n))<\frac{\delta \, n^{d-4}}{c_1 c_2}\right) <\varepsilon.
    \end{equation}
    where $c_2>0$ is a constant such that $\inf_{y \in \partial B(0,4n)}g_{d-4}(y)\geq c_2 \cdot n^{4-d}$.

    Using \eqref{maxBRW}, there exists $c>0$ such that
    \begin{equation*}
        \begin{split}
            \mathbf{P}\left(\ell_n\leq\lfloor c \, n^4\rfloor\right)<\frac{\varepsilon}{2} \,,
        \end{split}
    \end{equation*}
    and Proposition \ref{bcap-tight} shows that there exists $\delta_0>0$ such that
    \begin{equation*}
        \begin{split}
            \mathbf{P}\left(\mathrm{BCap}(\mathcal{T}^{\infty}_0[0,\lfloor cn^4\rfloor ])< \delta_0 \,  c^{(d-4)/4}n^{d-4}\right) <\frac{\varepsilon}{2}.
        \end{split}
    \end{equation*}
    So by the monotonicity of the branching capacity, and by choosing $\delta<c^{(d-4)/4}\, c_1 \, c_2 \, \delta_0$, we get~\eqref{main3}. 
    This completes the proof. 
\end{proof}

\begin{figure}[tbh]
    \centering
\includegraphics[width=0.35\linewidth]{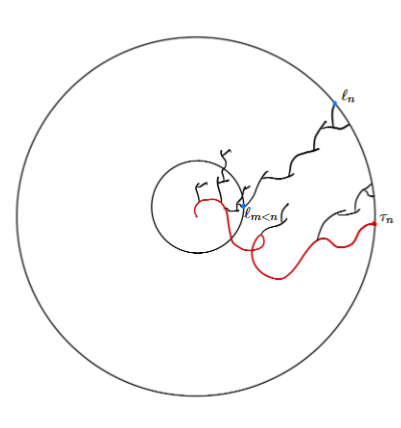}
    \caption{Illustration of $\tau_n$, $\ell_n$ and $\ell_{m<n}$. The red path represents the spine, and the two circles represent the balls $B_m$ and $B_n$. The sigma-field $\mathcal{F}_m$ is generated by the branching random walk inside $B_m$ up to the optional line $\eta_m$.}
    \label{illustration-randomtimes}
\end{figure}

The next step is a conditional version of
the preceding estimate, which will be used
to iterate intersection probabilities over
successive spatial scales.
We introduce the sigma-field $\mathcal{F}_n$ generated by the branching random walk explored up to the optional line:
\begin{equation*}
    \eta_n
    :=
    \left\{
        u\in\mathcal{T}^{\infty}:
        V(u)\notin B_n
        \text{ and }
        V(v)\in B_n
        \text{ for every }v\prec u
    \right\},
\end{equation*}
where $v\prec u$ means that $v$ is a strict ancestor of $u$.
In other words, $\eta_n$ consists of the particles
that are the first along their respective ancestral lines to leave~$B_n$.
For any $1\leq m < n$, we also denote by $\ell_{m<n}$ the first time that the unique path from the root to~$u_{\ell_n}$ hits $\partial B_m$; see Figure \ref{illustration-randomtimes}.

\begin{lemma}\label{lemma3}
Let $d\in\{5,6,7\}$. For every $n\in\mathbb{N}$ and
$\delta>0$, let
\begin{equation*}
    G_{n,\delta}:=\left\{\inf_{|x|\leq n}\widetilde{\mathbf{P}}\left(\widetilde{\mathcal{F}}^{\infty}_x[0,\widetilde{\tau}_{4n}]\longleftrightarrow\mathcal{T}^{\infty}_0[\ell_{n<4n},\ell_{4n}]\right)>\delta\right\}.
\end{equation*}
For every $\varepsilon>0$, there exist $\delta>0$ and
$n_0\geq1$ such that, for all $n\geq n_0$,
\begin{equation*}
    \mathbf{P}\left(
        G_{n,\delta}
        \,\middle|\,
        \mathcal{F}_n
    \right)
    \geq
    1-\varepsilon,
    \qquad
    \mathbf{P}\text{-a.s.}
\end{equation*}
\end{lemma}

\begin{proof}
By Lemma~4.9 in \cite{baihu}, conditionally on
$\mathcal{F}_n$, the law of
$\mathcal{T}^{\infty}_0[\ell_{n<4n},\ell_{4n}]$
is a mixture of two types of branching random walks. More precisely,
it is distributed either as a critical branching random walk started
from a point of the optional line $\eta_n$ and conditioned to leave
$B_{4n}$, or as an infinite branching random walk started from such
a point. In both cases, the branching random walk is stopped when it
first leaves $B_{4n}$.

Since the step distribution $\theta$ has finite support, for all large $n$ and every $w\in\eta_n$, we have
\begin{equation*}
    \max_{w\in\eta_n}|V(w)|
    \leq n +C \leq 2n
\end{equation*}
almost surely; the second inequality holds for $n$ large enough.
Thus, all the possible starting
points in this conditional mixture belong to $B_{2n}$. 
Therefore,
for every sufficiently large $n$,
\begin{equation}\label{conditional-mixture-step2}
    \mathbf{P}\left(
        (G_{n,\delta})^{c}
        \,\middle|\,
        \mathcal{F}_n
    \right)
    \leq
    \sup_{|y|\leq2n}
    \max\left\{
        P_{y,n}^{1},P_{y,n}^{2}
    \right\},
\end{equation}
where we have defined
\begin{equation*}
\begin{split}
    P_{y,n}^{1}&:= \mathbf{P}\bigg(
        \inf_{|x|\leq n}
        \widetilde{\mathbf{P}}\left(
            \widetilde{\mathcal{F}}^{\infty}_x
            [0,\widetilde{\tau}_{4n}]
            \longleftrightarrow
            \mathcal{T}^{c}_y[0,\ell_{4n}] \right)  \leq\delta\;\bigg|\;\ell_{4n}<\infty \bigg), \\[3pt]
        \text{ and } \qquad P_{y,n}^{2}&:=\mathbf{P}\bigg(
        \inf_{|x|\leq n}
        \widetilde{\mathbf{P}}\left(
            \widetilde{\mathcal{F}}^{\infty}_x
            [0,\widetilde{\tau}_{4n}]\longleftrightarrow\mathcal{T}^{\infty}_y[0,\ell_{4n}]\right)\leq\delta\bigg).
\end{split}
\end{equation*}

We first treat $P_{y,n}^{2}$. 
Fix $y\in B_{2n}$. 
Let $\alpha\in(0,1/2)$, to be chosen later, and let $B(y,\alpha n)$ be the ball centered at $y$ with radius $\alpha n$.
Denote by $\ell_{\alpha n}^{y}$ the first exit time, in
lexicographical order, of $\mathcal{T}^{\infty}_y$ from
$B(y,\alpha n)$. We also denote by
$\widetilde{\tau}_{\alpha n}^{y}$ the first entrance time of the
spine of $\widetilde{\mathcal{T}}^{\infty}_x$ into
$B(y,\alpha n)$.
The strong Markov property at time $\widetilde{\tau}_{\alpha n}^{y}$ along the spine of $\widetilde{\mathcal{T}}^{\infty}$ therefore gives (we refer to Figure~\ref{annulus} for an illustration)
\begin{equation}\label{eqmarkov-split}
\begin{split}
    \inf_{|x|\leq n}
    \widetilde{\mathbf{P}}\Big(
        \widetilde{\mathcal{F}}^{\infty}_x
        [0,\widetilde{\tau}_{4n}] & \longleftrightarrow
        \mathcal{T}^{\infty}_y[0,\ell_{4n}]
    \Big)\geq
    \inf_{|x|\leq n}
    \widetilde{\mathbf{P}}\left(
        \widetilde{\mathcal{F}}^{\infty}_x
        [0,\widetilde{\tau}_{4n}]\longleftrightarrow
        \mathcal{T}^{\infty}_y[0,\ell_{\alpha n}^{y}]
    \right)\\
    &\geq
    \inf_{|x|\leq n}
    \widetilde{\mathbf{P}}^{(S)}_x\left(
        \widetilde{\tau}_{\alpha n}^{y}
        <
        \widetilde{\tau}_{4n}
    \right)\times
    \inf_{|z-y|\leq\alpha n}
    \widetilde{\mathbf{P}}\left(
        \widetilde{\mathcal{F}}^{\infty}_z
        [0,\widetilde{\tau}_{4n}]\longleftrightarrow
        \mathcal{T}^{\infty}_y
        [0,\ell_{\alpha n}^{y}]
    \right),
\end{split}
\end{equation}
where $\widetilde{\mathbf{P}}^{(S)}_x$ denotes the law of the random walk along the spine of
$\widetilde{\mathcal{T}}^\infty_x$.
\begin{figure}[tbh]
    \centering
    \includegraphics[width=0.4\textwidth]{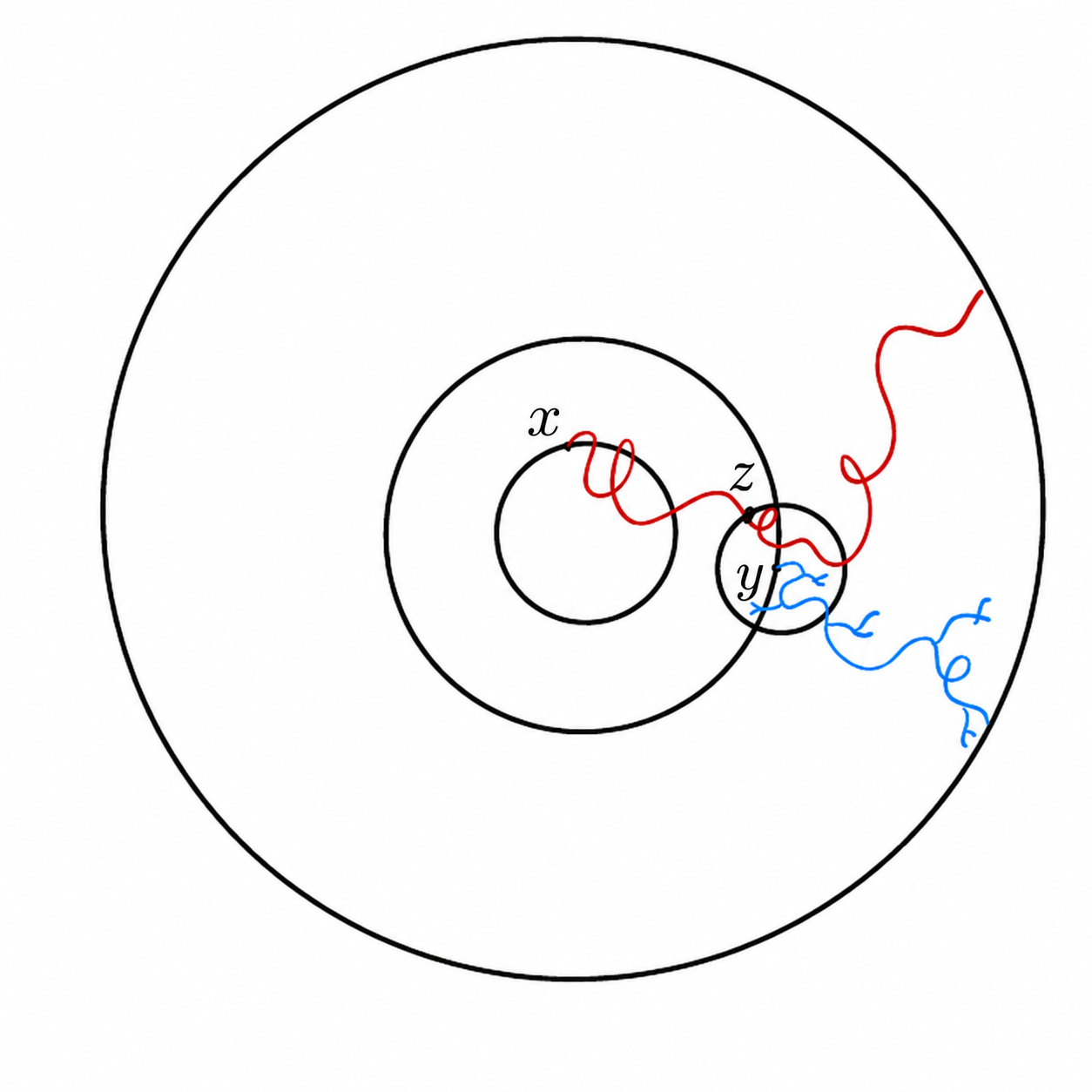}
    \caption{The red spine, started from $ x\in\partial B_n$, enters $B(y,\alpha n)$ at $z$, while the branching random walk rooted at $y\in B_{2n}$ is shown in blue.}
    \label{annulus}
\end{figure}

By standard estimates for the random walk with jump distribution
$\theta$, for every fixed $\alpha\in(0,1/2)$, there exists
$c_\alpha>0$ such that, for all sufficiently large $n$,
\begin{equation}\label{eqhitting-lower}
    \inf_{\substack{|x|\leq n\,, |y|\leq2n}}
    \widetilde{\mathbf{P}}^{(S)}_x\left(
        \widetilde{\tau}_{\alpha n}^{y}
        <\widetilde{\tau}_{4n}\right) \geq
    c_\alpha.
\end{equation}
On the other hand, for every $z$ satisfying $|z-y|\leq\alpha n$, the strong Markov
property at $\widetilde{\tau}_{4n}$ gives
\begin{equation}\label{eqdecomposition}
\begin{split}
    \widetilde{\mathbf{P}}\left(
        \widetilde{\mathcal{F}}^{\infty}_z
        [0,\widetilde{\tau}_{4n}]\longleftrightarrow
        \mathcal{T}^{\infty}_y
        [0,\ell_{\alpha n}^{y}]
    \right)
    &\geq
    \widetilde{\mathbf{P}}\left(
        \widetilde{\mathcal{T}}^{\infty}_z\longleftrightarrow
        \mathcal{T}^{\infty}_y
        [0,\ell_{\alpha n}^{y}]
    \right)-
    \sup_{|w|\geq4n}
    \widetilde{\mathbf{P}}\left(
        \widetilde{\mathcal{T}}^{\infty}_w\longleftrightarrow B(y,\alpha n)
    \right).
\end{split}
\end{equation}

Applying Lemma~\ref{lemma2}, we obtain that for every $\varepsilon>0$, there exists $\delta_0>0$ such that, for every
fixed $\alpha>0$ and all sufficiently large $n$,
\begin{equation}\label{fromthm1}
\begin{split}
    \mathbf{P}\bigg(
        \inf_{|z-y|\leq\alpha n}
        \widetilde{\mathbf{P}}\left(
            \widetilde{\mathcal{T}}^{\infty}_z\longleftrightarrow
            \mathcal{T}^{\infty}_y
            [0,\ell_{\alpha n}^{y}]
        \right)\geq\delta_0\bigg)\geq 1-\varepsilon.
\end{split}
\end{equation}
We stress that the constant $\delta_0$ does not depend on $y$ or $\alpha$.

We next control the last term in \eqref{eqdecomposition}. Uniformly
over $|y|\leq2n$ and $|w|\geq4n$, the distance between $w$ and
$B(y,\alpha n)$ is of order $n$. Hence, using the hitting estimate of Equation~\eqref{zhu2}, we get
\begin{equation}\label{bcapinf}
\begin{split}
    \sup_{|y|\leq2n}\sup_{|w|\geq4n}
    \widetilde{\mathbf{P}}\left(\widetilde{\mathcal{T}}^{\infty}_w\longleftrightarrow B(y,\alpha n) \right)&\leq  C\frac{\operatorname{BCap}\left( B(0,\alpha n)\right) }{n^{d-4}}\leq
    C'\alpha^{d-4}.
\end{split}
\end{equation}

We now choose $\alpha\in(0,1/2)$ sufficiently small so that $C'\alpha^{d-4} < \frac{\delta_0}{2}$.
Combining \eqref{eqdecomposition}, \eqref{fromthm1}, and
\eqref{bcapinf}, we obtain, uniformly over $|y|\leq2n$,
\begin{equation*}
\begin{split}
    \mathbf{P}\bigg(
        \inf_{|z-y|\leq\alpha n}
        \widetilde{\mathbf{P}}\left(
            \widetilde{\mathcal{F}}^{\infty}_z
            [0,\widetilde{\tau}_{4n}]\longleftrightarrow
            \mathcal{T}^{\infty}_y
            [0,\ell_{\alpha n}^{y}] \right)
        >\frac{\delta_0}{2}\bigg) \geq 1-\varepsilon.
\end{split}
\end{equation*}
It therefore follows from \eqref{eqmarkov-split} and
\eqref{eqhitting-lower} that, uniformly over $|y|\leq2n$,
\begin{equation*}
\begin{split}
    \mathbf{P}\bigg(
        \inf_{|x|\leq n}
        \widetilde{\mathbf{P}}\left(
            \widetilde{\mathcal{F}}^{\infty}_x
            [0,\widetilde{\tau}_{4n}]\longleftrightarrow
            \mathcal{T}^{\infty}_y
            [0,\ell_{4n}]
        \right)\geq \frac{c_\alpha\delta_0}{2}
    \bigg) \geq 1-\varepsilon.
\end{split}
\end{equation*}
Consequently, if $\delta<\frac{c_\alpha\delta_0}{2}$,
then, for all sufficiently large $n$, $\sup_{|y|\leq2n} P_{y,n}^{2}\leq \varepsilon$.

\smallskip
It remains to consider $P_{y,n}^{1}$. The same argument applies to
the critical branching random walk conditioned to leave $B_{4n}$.
More precisely, applying the absolute-continuity comparison between
a critical branching random walk and the infinite branching random
walk proved in \cite[Equations~(5.3),(5.4)]{zhu3}, we obtain that,
for all sufficiently large $n$, $\sup_{|y|\leq2n} P_{y,n}^{1}\leq\varepsilon$.

Combining the two estimates on $P_{y,n}^{1}, P_{y,n}^{2}$, we conclude that, for all sufficiently large $n$,
\begin{equation*}
    \mathbf{P}\left(G_{n,\delta}\,\middle|\,\mathcal{F}_n\right)
    \geq
    1-\varepsilon,
    \qquad
    \mathbf{P}\text{-a.s.}
    \qedhere
\end{equation*}
\end{proof}

\subsubsection{The multiscale argument}

We are now ready to prove the following rate of decay for the non-intersection probability.
\begin{lemma}
\label{lemma4-decay}
    Let $d\in\{5,6,7\}$. For every $p>0$, there exists
$q>0$ such that, for every $\varepsilon\in(0,1)$ sufficiently
small,
    \begin{equation*}
        \limsup_{n \rightarrow \infty}\mathbf{P}\bigg(
        \sup_{|x|<\varepsilon n}
        \widetilde{\mathbf{P}}\left(
            \widetilde{\mathcal{F}}^{\infty}_x
            [0,\widetilde{\tau}_n]\notconn
            \mathcal{T}^{\infty}_0[0,\ell_n]
        \right)> \varepsilon^q\bigg)< \varepsilon^p \,.
    \end{equation*}
\end{lemma}

\begin{proof}
Following Lawler's multiscale strategy in \cite{lawler1991intersections} based on cut times, we
introduce a sequence of geometrically increasing scales. 
Let $\varepsilon\in(0,1/16)$ and
\begin{equation*}
    C_\varepsilon
    :=
    \left\lfloor
        \frac{\log(1/\varepsilon)}{\log 4}
    \right\rfloor \,,
\end{equation*}
and define
\begin{equation*}
    r_k:=4^k\varepsilon n,
    \qquad
    0\leq k\leq C_\varepsilon.
\end{equation*}
We analyze the intersection of the two branching random walks
successively in the annuli (see Figure~\ref{annulus1} for an illustration)
\begin{equation*}
    B_{r_{k+1}}\setminus B_{r_k},
    \qquad
    0\leq k\leq C_\varepsilon-1\,.
\end{equation*}

\begin{figure}[tbh]
    \centering
    \includegraphics[width=0.5\textwidth]{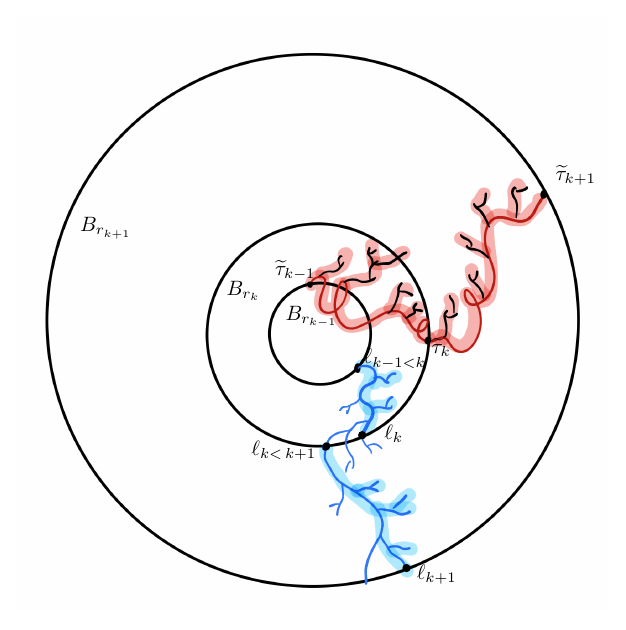}
    \caption{The decomposition between the radii $r_{k-1}$, $r_k$, and $r_{k+1}$. 
    The spine of $\widetilde{\mathcal{T}}^\infty$ is shown in red and the relevant part of $\mathcal{T}^\infty$ in blue.}
    \label{annulus1}
\end{figure}

If $\widetilde{\mathcal{F}}^{\infty}_x
    [0,\widetilde{\tau}_n]\notconn
    \mathcal{T}^{\infty}_0[0,\ell_n]$,
then the corresponding pieces do not intersect at any of the
scales $r_k$. 
Consequently,
\begin{equation*}
\begin{split}
    \sup_{|x|<\varepsilon n} &
    \widetilde{\mathbf{P}}\left(
        \widetilde{\mathcal{F}}^{\infty}_x
        [0,\widetilde{\tau}_n]\notconn
        \mathcal{T}^{\infty}_0[0,\ell_n]
    \right)\\
    &\quad\leq
    \sup_{|x|<\varepsilon n}
    \widetilde{\mathbf{P}}\Big(
        \widetilde{\mathcal{F}}^{\infty}_x
        [\widetilde{\tau}_{r_k},
        \widetilde{\tau}_{r_{k+1}}]\notconn
        \mathcal{T}^{\infty}_0
        [\ell_{r_k< r_{k+1}},\ell_{r_{k+1}}],
        \text{ for every }
        0\leq k<C_\varepsilon
    \Big).
\end{split}
\end{equation*}
Applying successively the strong Markov property along the spine of
$\widetilde{\mathcal{T}}^{\infty}$, we thus obtain
\begin{equation}\label{multiscale-product}
\begin{split}
    \sup_{|x|<\varepsilon n}
    \widetilde{\mathbf{P}}\left(
        \widetilde{\mathcal{F}}^{\infty}_x
        [0,\widetilde{\tau}_n]\notconn
        \mathcal{T}^{\infty}_0[0,\ell_n]
    \right)&\leq
    \prod_{k=0}^{C_\varepsilon-1}
    \left(1-X_{n,k}\right) \,,
\end{split}
\end{equation}
where, for every $k\in\{0,\ldots,C_\varepsilon-1\}$, we have defined
\begin{equation*}
\begin{split}
    X_{n,k}
    :=
    \inf_{|y|\leq r_k}
    \widetilde{\mathbf{P}}\Big(
        &
        \widetilde{\mathcal{F}}^{\infty}_y
        [0,\widetilde{\tau}_{r_{k+1}}]\longleftrightarrow
        \mathcal{T}^{\infty}_0
        [\ell_{r_k<r_{k+1}},\ell_{r_{k+1}}]
    \Big) \,.
\end{split}
\end{equation*}

Note that Lemma~\ref{lemma3} can be applied to estimate $X_{n,k}$ simultaneously at all the scales $r_k$. 
More precisely, for every $\varepsilon_0>0$, there
exists $\delta>0$ such that, for all sufficiently large $n$,
\begin{equation}\label{fromstep2}
    \mathbf{P}\left(
        X_{n,k}<\delta
        \,\middle|\,
        \mathcal{F}_{r_k}
    \right)
    \leq
    \varepsilon_0,
    \qquad
    0\leq k<C_\varepsilon.
\end{equation}

Let $I_{n,k}:=\mathbf{1}_{\{X_{n,k}<\delta\}}$ and declare a scale ``bad'' if $I_{n,k}=1$; note that \eqref{fromstep2} gives that $\mathbf{E}[I_{n,k}\mid \mathcal{F}_{r_k}] \leq \varepsilon_0$.  
If one has
\begin{equation*}
    \sum_{k=0}^{C_\varepsilon-1}I_{n,k}
    \leq
    \frac{C_\varepsilon}{2},
\end{equation*}
then at least \(C_\varepsilon/2\) of the variables \(X_{n,k}\)
are larger than or equal to \(\delta\). Hence,
\begin{equation}\label{product-good-scales}
    \prod_{k=0}^{C_\varepsilon-1}
    (1-X_{n,k})
    \leq
    (1-\delta)^{C_\varepsilon/2} \leq (1-\delta)^{\frac{\log(1/\varepsilon)}{4\log 4}}  = \varepsilon^{q}\,,
\end{equation}
where we have used that $C_\varepsilon\geq\frac{1}{2}\frac{\log(1/\varepsilon)}{\log 4}$ (since $\varepsilon <1/16$) and where we have set $q:=\frac{-\log(1-\delta)}{4\log 4}$.

Combining \eqref{multiscale-product} and
\eqref{product-good-scales}, we thus get
\begin{equation}
\label{reduction-bad-scales}
    \mathbf{P}\bigg(
        \sup_{|x|<\varepsilon n}
        \widetilde{\mathbf{P}}\left(
            \widetilde{\mathcal{F}}^{\infty}_x
            [0,\widetilde{\tau}_n]\notconn
            \mathcal{T}^{\infty}_0[0,\ell_n]
        \right)
        >
        \varepsilon^q
    \bigg)\leq
    \mathbf{P}\bigg(
        \sum_{k=0}^{C_\varepsilon-1}I_{n,k}
        > \frac{C_\varepsilon}{2}
    \bigg).
\end{equation}

We next estimate the number of bad scales. 
Recalling that $I_{n,k} =  \mathbf{1}_{\{X_{n,k}<\delta\}}$, for every $\lambda>0$ and any $k\geq 0$, we have
\begin{equation*}
\begin{split}
    \mathbf{E}\left[
        e^{\lambda I_{n,k}}
        \,\middle|\,
        \mathcal{F}_{r_k}
    \right]
    &=
    1+
    \big(e^\lambda-1\big)
    \mathbf{P}\left(
        X_{n,k}<\delta
        \,\middle|\,
        \mathcal{F}_{r_k}
    \right)\\
    &\leq
    1+\varepsilon_0\big(e^\lambda-1\big)\leq
    \exp\big(
        \varepsilon_0(e^\lambda-1)
    \big),
\end{split}
\end{equation*}
where we have also used \eqref{fromstep2}.

Moreover, since $I_{n,k}$ is measurable with respect to
$\mathcal{F}_{r_{k+1}}$, by iterating conditional expectations, we obtain that
\begin{equation*}
    \mathbf{E}\bigg[
        \exp\bigg(
            \lambda
            \sum_{k=0}^{C_\varepsilon-1}I_{n,k}
        \bigg)
    \bigg]
    \leq
    \exp\big(
    \varepsilon_0 (e^\lambda-1) C_\varepsilon
    \big).
\end{equation*}
The exponential Markov inequality now gives
\begin{equation}\label{bad-scales-bound}
    \mathbf{P}\bigg(
        \sum_{k=0}^{C_\varepsilon-1}I_{n,k}
        >
        \frac{C_\varepsilon}{2}
    \bigg)
    \leq
    \exp\Big(
        -\frac{\lambda C_\varepsilon}{2}
        +\varepsilon_0 (e^\lambda-1) C_\varepsilon\Big)
    =
    \exp\left(
        -a C_\varepsilon
    \right),
\end{equation}
where $a:=\frac{\lambda}{2}-\varepsilon_0(e^\lambda-1)$.
Let now $p>0$ be fixed. 
We first choose $\lambda>0$ sufficiently large and then
$\varepsilon_0>0$ sufficiently small so that $a>p\log 4$.
Since $C_\varepsilon\geq \frac{\log(1/\varepsilon)}{\log 4}-1$,
we thus obtain
\begin{equation*}
    \mathbf{P}\bigg(
    \sum_{k=0}^{C_\varepsilon-1}I_{n,k}
        > \frac{C_\varepsilon}{2}
    \bigg) 
    \leq \exp(-aC_\varepsilon)
    \leq e^a\varepsilon^{a/\log 4}.
\end{equation*}
Because $a/\log 4>p$, the right-hand side is smaller than
$\varepsilon^p$ for all sufficiently small $\varepsilon$.

Combining this estimate with \eqref{reduction-bad-scales} proves the desired bound in Lemma~\ref{lemma4-decay}.
\end{proof}

Note that Lemma~\ref{lemma4-decay} estimates hitting probabilities for branching random walks and forests stopped at random times.
We next transfer these estimates to
deterministic exploration times, at the cost of introducing an additional localization event $\widetilde{E}_{n,\varepsilon}$.

To define $\widetilde{E}_{n,\varepsilon}$, for every $m\geq0$,
let $\widetilde{N}_m$ denote the total number of genealogical
vertices contained in the trees attached to the spine vertices
$\phi_0,\ldots,\phi_m$, including the spine vertices themselves. 
If
$\widetilde{\mathcal{T}}_i$ denotes the collection of non-spine
vertices in the bush attached to $\phi_i$, then
\begin{equation}\label{def_Nm}
    \widetilde{N}_m=(m+1)+\sum_{i=0}^{m}
    \#\widetilde{\mathcal{T}}_i.
\end{equation}
Omitting the integer part to lighten notation and assuming for simplicity that $\varepsilon^{1/4}n^2$ is an integer, we set
\begin{equation*}
    \widetilde{E}_{n,\varepsilon}
    :=\left\{\widetilde{N}_{         \varepsilon^{1/4}n^2}\leq n^4\right\}.
\end{equation*}
The event $\widetilde E_{n,\varepsilon}$ guarantees that the forest attached to the first $\varepsilon^{1/4}n^2$ spine vertices is entirely contained in the first $n^4$ vertices of the lexicographical exploration.

\begin{lemma}
\label{decaylemma}
Let $d\in\{5,6,7\}$. For every $p>0$, there exists
$q>0$ such that, for every $\varepsilon\in(0,1)$ sufficiently
small,
\begin{equation*}
\begin{split}
    \limsup_{n\to\infty}
    \mathbf{P}\bigg(
        \sup_{|x|<\varepsilon n}
        \widetilde{\mathbf{P}}\left(
            \widetilde{E}_{n,\varepsilon},
            \,
            \widetilde{\mathcal{T}}^{\infty}_x[0,n^4]\notconn
            \mathcal{T}^{\infty}_0[0,n^4]
        \right)
        >
        \varepsilon^q
    \bigg)
    <
    \varepsilon^p.
\end{split}
\end{equation*}
\end{lemma}

\begin{proof}
Fix $p>0$. 
Let $q_0>0$ be the exponent given by Lemma~\ref{lemma4-decay} for the
parameter $p_0:=2(p+1)$, and set
$q:=\frac{q_0}{4}$.

\smallskip
If $\ell_{\varepsilon^{1/2}n}\leq n^4$, then we have 
$\mathcal{T}^{\infty}_0
    [0,\ell_{\varepsilon^{1/2}n}]
    \subseteq
    \mathcal{T}^{\infty}_0[0,n^4]$.
Consequently,
\begin{equation*}
\begin{split}
    \mathbf{P}&\bigg(
        \sup_{|x|<\varepsilon n}
        \widetilde{\mathbf{P}}\left(
            \widetilde{E}_{n,\varepsilon},
            \,
            \widetilde{\mathcal{T}}^{\infty}_x[0,n^4]\notconn
            \mathcal{T}^{\infty}_0[0,n^4]\right)>\varepsilon^q\bigg)\\
    &\leq\mathbf{P}\bigg(
        \sup_{|x|<\varepsilon n}\widetilde{\mathbf{P}}\left(\widetilde{E}_{n,\varepsilon},\,\widetilde{\mathcal{T}}^{\infty}_x[0,n^4]\notconn\mathcal{T}^{\infty}_0[0,\ell_{\varepsilon^{1/2}n}]\right)>\varepsilon^q\bigg)+\mathbf{P}\left(\ell_{\varepsilon^{1/2}n}>n^4\right).
\end{split}
\end{equation*}

Since $\left\{\ell_{\varepsilon^{1/2}n}>n^4\right\}\subseteq\left\{\max_{0\leq i\leq n^4}|V(u_i)|\leq\varepsilon^{1/2}n
    \right\}$, 
by Lemma~4.4 in \cite{baihu}, there exist constants
$c_1,c_2>0$ such that
\begin{equation}\label{fixed-target-exit}
    \limsup_{n\to\infty}
    \mathbf{P}\left(
        \ell_{\varepsilon^{1/2}n}>n^4\right)\leq c_1\exp\left(
        -\frac{c_2}{\varepsilon^{1/2}}\right).
\end{equation}

On the event $\widetilde{E}_{n,\varepsilon}$, all the genealogical
vertices contributing to $\widetilde{\mathcal{F}}^{\infty}_x
    [0, \varepsilon^{1/4}n^2]$ are contained among the first $n^4$ vertices of
$\widetilde{\mathcal{T}}^{\infty}_x$. Hence, for every
$|x|<\varepsilon n$,
\begin{equation*}
    \widetilde{\mathbf{P}}\left(
        \widetilde{E}_{n,\varepsilon},\,\widetilde{\mathcal{T}}^{\infty}_x[0,n^4]\notconn\mathcal{T}^{\infty}_0\left[0,\ell_{\varepsilon^{1/2}n}\right]\right)
    \leq
    \widetilde{\mathbf{P}}\left(
        \widetilde{\mathcal{F}}^{\infty}_x\big[0,         \varepsilon^{1/4}n^2 \big]\notconn
        \mathcal{T}^{\infty}_0
        [0,\ell_{\varepsilon^{1/2}n}]\right).
\end{equation*}
If $\widetilde{\tau}_{\varepsilon^{1/2}n}
    \leq\varepsilon^{1/4}n^2$,
then we have
$\widetilde{\mathcal{F}}^{\infty}_x
    [0,\widetilde{\tau}_{\varepsilon^{1/2}n}]
    \subseteq
    \widetilde{\mathcal{F}}^{\infty}_x
    [0,\varepsilon^{1/4}n^2]$.
It follows that
\begin{equation}\label{cases-spine-exit}
\begin{split}
    \widetilde{\mathbf{P}}\left(
        \widetilde{\mathcal{F}}^{\infty}_x\big[0,         \varepsilon^{1/4}n^2\big]
        \notconn\mathcal{T}^{\infty}_0
        [0,\ell_{\varepsilon^{1/2}n}]\right)
    &\leq
    \widetilde{\mathbf{P}}\left(
        \widetilde{\tau}_{\varepsilon^{1/2}n} >         \varepsilon^{1/4}n^2 \right)\\
    & \qquad+
    \widetilde{\mathbf{P}}\left(
        \widetilde{\mathcal{F}}^{\infty}_x[0,\widetilde{\tau}_{\varepsilon^{1/2}n}]\notconn\mathcal{T}^{\infty}_0[0,\ell_{\varepsilon^{1/2}n}]\right).
\end{split}
\end{equation}

The standard exit-time estimate for a symmetric finite-range random
walk, see for instance Proposition~2.4.5 in \cite{modernintro},
gives constants $c_3,c_4>0$ such that, uniformly over
$|x|<\varepsilon n$,
\begin{equation}\label{spine-exit-bound}
    \widetilde{\mathbf{P}}^{(S)}_x\left(\widetilde{\tau}_{\varepsilon^{1/2}n}>\varepsilon^{1/4}n^2\right)\leq c_3
    \exp\left(-\frac{c_4}{\varepsilon^{3/4}}\right) \leq \frac12 \varepsilon^{q}
\end{equation}
for all sufficiently large $n$, the last inequality holding for $\varepsilon$ small enough.
Combining the preceding inequalities, we thus obtain
\begin{equation}\label{fixed-time-reduction}
\begin{split}
    \limsup_{n\to\infty}
    \mathbf{P}&\bigg(
        \sup_{|x|<\varepsilon n}
        \widetilde{\mathbf{P}}\left(
            \widetilde{E}_{n,\varepsilon},
            \,\widetilde{\mathcal{T}}^{\infty}_x[0,n^4]\notconn
            \mathcal{T}^{\infty}_0[0,n^4]\right) >\varepsilon^q\bigg)\\
    &\qquad\leq
    c_1\exp\left(
        -\frac{c_2}{\varepsilon^{1/2}}\right)+
    \limsup_{n\to\infty}
    \mathbf{P}\big(
        Q_{n,\varepsilon}>\tfrac12 \varepsilon^q\big).
\end{split}
\end{equation}
where we have set
\begin{equation*}
    Q_{n,\varepsilon}
    :=
    \sup_{|x|<\varepsilon n}
    \widetilde{\mathbf{P}}\left(
        \widetilde{\mathcal{F}}^{\infty}_x[0,\widetilde{\tau}_{\varepsilon^{1/2}n}]\notconn\mathcal{T}^{\infty}_0[0,\ell_{\varepsilon^{1/2}n}] \right).
\end{equation*}

We now apply Lemma~\ref{lemma4-decay} with $\varepsilon^{1/2}n$
in place of $n$ and with $\varepsilon^{1/2}$ in place of
$\varepsilon$.
By the choice of $p_0=2(p+1)$ and $q_0$, we get
\begin{equation*}
    \limsup_{n\to\infty}
    \mathbf{P}\Big(
        Q_{n,\varepsilon}>\big(\varepsilon^{1/2}\big)^{q_0}\Big) <\big(\varepsilon^{1/2}\big)^{2(p+1)}=\varepsilon^{p+1}.
\end{equation*}

Since $\frac12 \varepsilon^{q} \geq \varepsilon^{q_0/2}$ for $\varepsilon$ sufficiently small (recall that $q = q_0/4$) 
it follows from \eqref{fixed-time-reduction} that
\begin{equation*}
    \limsup_{n\to\infty}
    \mathbf{P}\bigg(
        \sup_{|x|<\varepsilon n}
        \widetilde{\mathbf{P}} \left(\widetilde{E}_{n,\varepsilon},\,\widetilde{\mathcal{T}}^{\infty}_x[0,n^4]\notconn\mathcal{T}^{\infty}_0[0,n^4]\right)>\varepsilon^q\bigg)\leq c_1\exp\left(-\frac{c_2}{\varepsilon^{1/2}}\right)+\varepsilon^{p+1}.
\end{equation*}
For every sufficiently small $\varepsilon$, the right-hand side is
strictly smaller than $\varepsilon^p$. This completes the proof.
\end{proof}

We are now ready to conclude the proof of our first theorem.

\begin{proof}[Proof of Theorem \ref{thm1}]
Recall the definitions of $\widetilde{\mathcal T}_i$
and $\widetilde N_m$ given in Equation \eqref{def_Nm}.
Since $\widetilde{\mathcal{T}}_i$ denotes the collection of non-spine
vertices in the bush attached to $\phi_i$, then by denoting by $C_i$ the number of non-spine children of $\phi_i$, we can see that
\begin{equation*}
    \#\widetilde{\mathcal{T}}_i=\sum_{j=0}^{C_i}\#\mathcal{T}^c_{u_j^{(i)}},
\end{equation*}
where for $j \in \{1,\dots, C_i\}$, $u_j^{(i)}$ is the $j$-th child of $\phi_i$ and $\mathcal{T}^c_{u_j^{(i)}}$ is the tree attached to that vertex. Moreover, for any $M\geq 1$,
\begin{equation*}
    \mathbf{P}\big(\widetilde{N}_m>n^4 \big) \leq \mathbf{P}\Big(
        \widetilde{N}_m > n^4 \, , \sum_{i=0}^mC_i\leq M \Big)+  \mathbf{P}\Big(\sum_{i=0}^m C_i >M\Big).
\end{equation*}
By Markov's inequality, and since $\mu$ has mean one and variance $\sigma^2$, we have
\begin{equation*}
    \begin{split}
        \mathbf{P}\Big(\sum_{i=0}^m C_i >M\Big) & \leq \frac{(m+1)\mathbf{E}\big[C_0\big]}{M}\leq \frac{(m+1)\sum_{k\geq 0} k\hat{\mu}(k)}{M}=\frac{\sigma^2(m+1)}{2M},
    \end{split}
\end{equation*}
by the definition of $\hat{\mu}$. 
Then, since for any $i\leq m$ and any $j \leq C_i$, the trees attached to $u_j^{(i)}$ are independent critical Galton-Watson trees, we get
\begin{equation*}
        \mathbf{P}\big(\widetilde{N}_m>n^4\big) \leq \mathbf{P}\Big(\sum_{i=1}^M\#\mathcal{T}^c_i>n^4-m-1\Big)+\frac{\sigma^2(m+1)}{2M},
\end{equation*}
where $\mathcal{T}^c_i$ are independent critical Galton-Watson trees. 
Now, by Dwass's formula \cite{dwass} and the local central limit theorem, we have $\mathbf{P}(\#\mathcal{T}^c=k)\leq C k^{-3/2}$. Consequently, $\mathbf{P}(\#\mathcal{T}^c>k)\lesssim k^{-1/2}$ and $\widetilde{\mathbf{E}}\big[\#\mathcal{T}^c\mathds{1}_{\#\mathcal{T}^c\leq t}\big]\lesssim \sqrt{t}$. 
Then by letting $k:=n^4-m-1$, we get that
\begin{equation*}
    \begin{split}
        \mathbf{P}\Big(\sum_{i=1}^M\#\mathcal{T}^c_i>k\Big)&\leq \mathbf{P}\big(\max_{1 \leq i \leq M}\#\mathcal{T}^c_i>k\big)+\mathbf{P}\Big(\sum_{i=1}^M\#\mathcal{T}^c_i\mathds{1}_{\#\mathcal{T}^c_i\leq k}>k\Big)\\
        & \leq M\,\mathbf{P}\big(\#\mathcal{T}^c_1>k\big)+ \frac{M}{k}\mathbf{E}\big[\#\mathcal{T}^c_1\mathds{1}_{\#\mathcal{T}^c_1\leq k}\big] \leq C\frac{M}{\sqrt{k}}, 
    \end{split}
\end{equation*}
where in the second step we used a union bound for the first term, and Markov's inequality for the second.

By taking $m=\lfloor\varepsilon^{1/4}n^2\rfloor$ and $M=\lfloor\varepsilon^{1/8}n^2\rfloor$, we get
\begin{equation}
\label{event_En}
\begin{split}
    \limsup_{n\to\infty}
    \widetilde{\mathbf{P}}\big(
         \widetilde E_{n,\varepsilon}^c \big)
    &\leq C\varepsilon^{1/8}.
\end{split}
\end{equation}
Using this estimate, together with Lemma~\ref{decaylemma}, 
we obtain that for every sufficiently small $\varepsilon>0$,
\begin{equation*}
    \begin{split}
        \limsup_{n \rightarrow \infty}&\, \mathbf{E}\bigg[\sup_{|x| \leq \varepsilon n} \widetilde{\mathbf{P}} \left( \widetilde{\mathcal{T}}^{\infty}_x[0,n^4] \notconn  \mathcal{T}^{\infty}_0[0,n^4] \right)\bigg]\\
        & \leq \limsup_{n \rightarrow \infty}\widetilde{\mathbf{P}}\big(
         \widetilde E_{n,\varepsilon}^c \big) +\varepsilon^q+\limsup_{n \rightarrow \infty}\mathbf{P}\bigg(
        \sup_{|x|<\varepsilon n}
        \widetilde{\mathbf{P}}\left(\widetilde{E}_{n,\varepsilon},\,\widetilde{\mathcal{T}}^{\infty}_x[0,n^4]\notconn\mathcal{T}^{\infty}_0[0,n^4]\right)>\varepsilon^q\bigg)\\
        & \leq C\varepsilon^{1/8}+\varepsilon^q+\varepsilon^p\leq c \varepsilon^\beta  \,,
    \end{split}
\end{equation*}
for some $c,\beta>0$.
This finishes the proof of Theorem~\ref{thm1}.
\end{proof}

\subsection{The invariant infinite tree}
\label{invariant-tree}

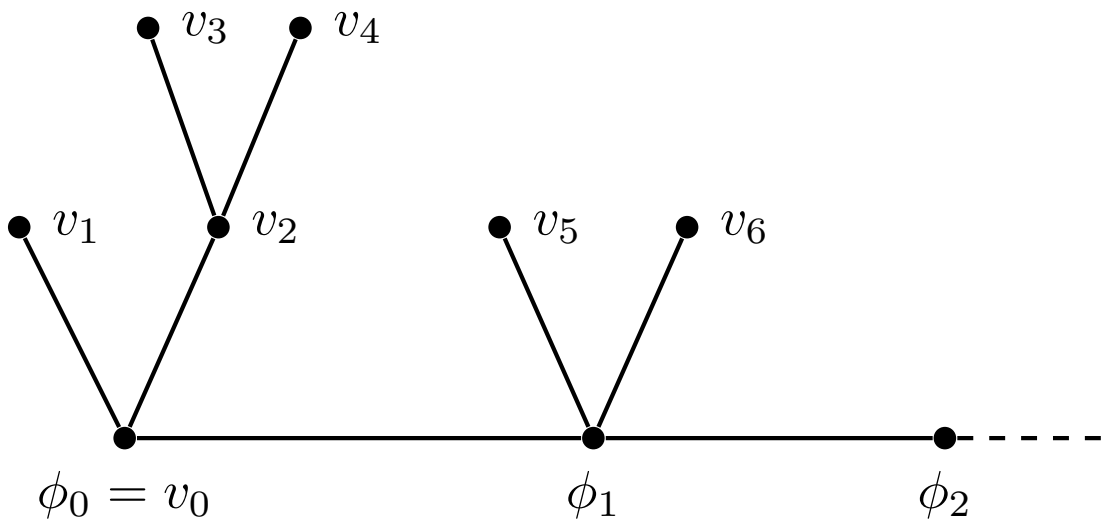
\begin{figure}[t]
\centering
\begin{tikzpicture}[
    scale=1.55,
    every node/.style={font=\small},
    dot/.style={circle,fill=black,inner sep=1.5pt}
]
    \node[dot,label=below:{$\phi_0=v_0$}] (p0) at (0,0) {};
    \node[dot,label=below:{$\phi_1$}] (p1) at (2,0) {};
    \node[dot,label=below:{$\phi_2$}] (p2) at (3.5,0) {};

    \draw[thick] (p0)--(p1)--(p2);
    \draw[thick,dashed] (p2)--(4.2,0);

    \node[dot,label=right:{$v_1$}] (v1) at (-0.45,0.9) {};
    \node[dot,label=right:{$v_2$}] (v2) at (0.4,0.9) {};
    \node[dot,label=right:{$v_3$}] (v3) at (0.1,1.75) {};
    \node[dot,label=right:{$v_4$}] (v4) at (0.75,1.75) {};

    \draw[thick] (p0)--(v1);
    \draw[thick] (p0)--(v2);
    \draw[thick] (v2)--(v3);
    \draw[thick] (v2)--(v4);

    \node[dot,label=right:{$v_5$}] (v5) at (1.6,0.9) {};
    \node[dot,label=right:{$v_6$}] (v6) at (2.4,0.9) {};

    \draw[thick] (p1)--(v5);
    \draw[thick] (p1)--(v6);
\end{tikzpicture}
\caption{The invariant infinite tree
$\mathcal{T}^{\mathrm{I}}$. Note that the numbering of the vertices is different than in Figure~\ref{inftree}, as the spine vertices are not included in the exploration (except $\phi_0$).}
\label{infinvtree}
\end{figure}

We now introduce a modification of
$\mathcal{T}^{\infty}$, called invariant tree and denoted $\mathcal{T}^{\mathrm{I}}$, whose spatial exploration has stationary
increments. 
This property will be used later to translate different
portions of the range to the origin.
It is
constructed from an infinite spine
$(\phi_i)_{i\geq0}$:
\begin{itemize}
    \item at every spine vertex $\phi_i$, with $i\geq1$,
we use the same construction as for $\mathcal{T}^{\infty}$;
    \item at the root $\phi_0$, we identify the root of an independent critical Galton--Watson tree with~$\phi_0$.
\end{itemize}
We explore $\mathcal{T}^{\mathrm{I}}$ in lexicographical order,
without including the spine vertices
$(\phi_i)_{i\geq1}$ in the exploration. We denote the resulting
sequence by $(v_k)_{k\geq0}$, with $v_0=\phi_0$, and write
\begin{equation*}
    \mathcal{T}^{\mathrm{I}}_0[a,b]:=\left\{V^{\mathrm{I}}(v_k):a\leq k\leq b\right\}\,,
\end{equation*}
see Figure~\ref{infinvtree} for an illustration.
The law of the corresponding branching random walk is denoted by
$\mathbf{P}^{\mathrm{I}}$.

The reason for introducing this \textit{invariant tree} is the following stationary
increment property: under~$\mathbf{P}^{\mathrm{I}}$, for every
$i\geq0$,
\begin{equation}
\label{invariant-stationarity}
    \left(V^{\mathrm{I}}(v_{i+k})-V^{\mathrm{I}}(v_i) \right)_{k\geq0}
    \overset{\mathrm{law}}{=}\left(V^{\mathrm{I}}(v_k)\right)_{k\geq0}.
\end{equation}
This is the analogue of Equation~(4.1) in \cite{baihu}.

We now show that the intersection probability estimates from the previous section can be transferred to the invariant tree~$\mathcal{T}^{\mathrm{I}}$. This will later allow us to control the non-intersection probability for different portions of its range. 
The invariance property will play a crucial role in this step, as it ensures that these portions have the same distribution.

\begin{lemma}
\label{decaytreeinv}
Let $d=7$. 
For every $p>0$, there exists $q>0$ such that, for
every sufficiently small $\varepsilon\in(0,1)$,
\begin{equation*}
\begin{split}
    \limsup_{n\to\infty}
    \mathbf{P}^{\mathrm{I}}\bigg(
        \sup_{|x|<\varepsilon n}
        \widetilde{\mathbf{P}}\left(\widetilde{E}_{n,\varepsilon},\,\widetilde{\mathcal{T}}^{\infty}_x[0,n^4]\notconn\mathcal{T}^{\mathrm{I}}_0[0,n^4] \right) >\varepsilon^q\bigg) <\varepsilon^p.
\end{split}
\end{equation*}
\end{lemma}

We prove this lemma only in dimension $d=7$ (see Remark~\ref{invariant-dimension-remark} below). 
We will use it to derive Theorem~\ref{maininfty} first in dimension $d=7$, then in dimensions $d=5$ and $d=6$ by projections.

\begin{proof}
Fix $p>0$. 
Let $q_0>0$ be the exponent given by Lemma~\ref{lemma4-decay} for the
parameter $p_0:=2(p+2)$, and set
$q:=\frac{q_0}{4}$.

Arguing as in the proof of Lemma~\ref{decaylemma}, the definition
of $\widetilde{E}_{n,\varepsilon}$ and the exit-time estimate for
the spine (recall~\eqref{cases-spine-exit} and \eqref{spine-exit-bound}) give
\begin{equation}
\label{invariant-fixed-reduction}
\begin{split}
    \sup_{|x|<\varepsilon n}
    \widetilde{\mathbf{P}}&\Big(
        \widetilde{E}_{n,\varepsilon},
        \,
        \widetilde{\mathcal{T}}^{\infty}_x[0,n^4]
        \notconn
        \mathcal{T}^{\mathrm{I}}_0[0,n^4]
        \Big) \\
    &\qquad\leq c_3
    \exp\left(-\frac{c_4}{\varepsilon^{3/4}}\right) +
    \sup_{|x|<\varepsilon n}
    \widetilde{\mathbf{P}}\left(\widetilde{\mathcal{F}}^{\infty}_x[0,\widetilde{\tau}_{\varepsilon^{1/2}n}]\notconn\mathcal{T}^{\mathrm{I}}_0[0,n^4]\right),
\end{split}
\end{equation}
We may discard the part of the forest explored before
$\widetilde{\tau}_{4\varepsilon n}$,  therefore
\begin{equation*}
  \widetilde{\mathbf{P}}\left(
        \widetilde{\mathcal{F}}^{\infty}_x\left[0,\widetilde{\tau}_{\varepsilon^{1/2}n}\right]
        \notconn\mathcal{T}^{\mathrm{I}}_0[0,n^4]\right)
        \leq
    \widetilde{\mathbf{P}}\left(\widetilde{\mathcal{F}}^{\infty}_x\left[\widetilde{\tau}_{4\varepsilon n},\widetilde{\tau}_{\varepsilon^{1/2}n}\right]\notconn\mathcal{T}^{\mathrm{I}}_0[0,n^4]\right).
\end{equation*}
Letting $\widetilde{S}$ denote the random walk followed by the spine
of $\widetilde{\mathcal{T}}^{\infty}$ and denoting 
\begin{equation*}
    h_{4\varepsilon n}(x,y)
    :=\widetilde{\mathbf{P}}^{(S)}_x
    \big(\widetilde{S}_{\widetilde{\tau}_{4\varepsilon n}}=y\big)
\end{equation*}
its exit
distribution,
the strong Markov property along the spine gives
\begin{equation*}
   \widetilde{\mathbf{P}} \left(\widetilde{\mathcal{F}}^{\infty}_x\left[\widetilde{\tau}_{4\varepsilon n},\widetilde{\tau}_{\varepsilon^{1/2}n}\right]\notconn\mathcal{T}^{\mathrm{I}}_0[0,n^4] \right)
    =
    \sum_{y\in\mathbb{Z}^d}
    h_{4\varepsilon n}(x,y)
    \widetilde{\mathbf{P}}\left(\widetilde{\mathcal{F}}^{\infty}_y\left[0,\widetilde{\tau}_{\varepsilon^{1/2}n}\right]\notconn
        \mathcal{T}^{\mathrm{I}}_0[0,n^4]
        \right).
\end{equation*}

By harmonic measure comparison for symmetric irreducible random walks, see Lemma~6.3.7 in~\cite{modernintro}, there exists $C>0$ such that, for all
sufficiently large $n$,
\begin{equation*}
    h_{4\varepsilon n}(x,y)
    \leq
    C\, h_{4\varepsilon n}(0,y),
    \qquad|x|\leq\frac{4 \varepsilon n}{4},
    \quad y\in\mathbb{Z}^d.
\end{equation*}
It follows that
\begin{equation}
\label{invariant-harmonic-comparison}
\begin{split}
    \sup_{|x|<\varepsilon n}
    \widetilde{\mathbf{P}}&\left(
        \widetilde{\mathcal{F}}^{\infty}_x\left[0,\widetilde{\tau}_{\varepsilon^{1/2}n}\right]\notconn\mathcal{T}^{\mathrm{I}}_0[0,n^4]\right)\\
    &\qquad\leq
    C \,
    \sum_{y\in\mathbb{Z}^d}
    h_{4\varepsilon n}(0,y)\,
    \widetilde{\mathbf{P}}\left(
        \widetilde{\mathcal{F}}^{\infty}_y\left[0,\widetilde{\tau}_{\varepsilon^{1/2}n}\right]
        \notconn
        \mathcal{T}^{\mathrm{I}}_0[0,n^4]
         \right).
\end{split}
\end{equation}

We now use a coupling between
$\mathcal{T}^{\mathrm{I}}$ and $\mathcal{T}^{\infty}$.
Let $t_0^{\mathrm{I}}$ denote the number of non-root vertices in
the critical Galton--Watson tree attached to $\phi_0$. By
Equation~(4.15) in \cite{baihu}, one may construct, under
$\mathbf{P}^{\mathrm{I}}$, a copy of $\mathcal{T}^{\infty}$ and an independent random variable $X$ with distribution $\theta$, such that for every $m\geq1$,
\begin{equation}
\label{invariant-coupling}
    \left\{V(u_i)+X:1\leq i\leq m,\,u_i\notin\{\phi_j:j\geq0\}
    \right\} \subseteq
    \mathcal{T}^{\mathrm{I}}_0
    \left[t_0^{\mathrm{I}}+1,
        t_0^{\mathrm{I}}+m \right],
    \qquad
    \mathbf{P}^{\mathrm{I}}\text{-a.s.}
\end{equation}
On the event $\{t_0^{\mathrm{I}}<\tfrac12n^4\}$, the set on the
right-hand side of \eqref{invariant-coupling}, with $m=\tfrac12n^4$ (we omit integer parts for simplicity), is
contained in $\mathcal{T}^{\mathrm{I}}_0[0,n^4]$. Hence, for every
$y\in\mathbb{Z}^d$,
\begin{equation}
\label{invariant-coupling-bound}
\begin{split}
    \widetilde{\mathbf{P}}\Big(\widetilde{\mathcal{F}}^{\infty}_y\left[0,\widetilde{\tau}_{\varepsilon^{1/2}n}\right] \notconn \mathcal{T}^{\mathrm{I}}_0[0,n^4]\Big) \qquad & \\ 
    \leq
        \mathbf{1}_{\left\{t_0^{\mathrm{I}}\geq \frac12 n^4\right\}}
    +\widetilde{\mathbf{P}}
    & \left(\widetilde{\mathcal{F}}^{\infty}_y\left[0,\widetilde{\tau}_{\varepsilon^{1/2}n}\right]\notconn\left(\mathcal{T}^{\infty}_0\left[1,\tfrac12n^4\right]+X\right) \right)  \\
    &  +
    \widetilde{\mathbf{P}}\left(
        \widetilde{\mathcal{F}}^{\infty}_y\left[0,\widetilde{\tau}_{\varepsilon^{1/2}n}\right] \longleftrightarrow
        \left\{ V(\phi_i)+X:i\geq1\right\}
    \right).
\end{split}
\end{equation}
We next remove the translation by $X$ in the second term. 
We have
\begin{equation}
\label{translated-ball-correction}
    \widetilde{\mathbf{P}}\left(
        \widetilde{\mathcal{F}}^{\infty}_y\left[0,\widetilde{\tau}_{\varepsilon^{1/2}n}\right]\notconn\left(\mathcal{T}^{\infty}_0\left[1,\tfrac12n^4\right]+X
        \right)\right)
\leq
    \widetilde{\mathbf{P}}\left(\widetilde{\mathcal{F}}^{\infty}_{y-X}\big[0,\widetilde{\tau}_{\varepsilon^{1/2}n/2}\big]\notconn\mathcal{T}^{\infty}_0\left[1,\tfrac12n^4\right]\right).
\end{equation}

On the event $\{|X|\leq\varepsilon n\}$ and for all sufficiently large
$n$ we have $ 3\varepsilon n \leq|y-X|\leq 6\varepsilon n$ whenever $h_{4\varepsilon n}(0,y)>0$.
Combining \eqref{invariant-harmonic-comparison},
\eqref{invariant-coupling-bound}, and
\eqref{translated-ball-correction}, we thus obtain
\begin{equation}
\label{invariant-main-decomposition}
    \sup_{|x|<\varepsilon n}
    \widetilde{\mathbf{P}}\left(
        \widetilde{\mathcal{F}}^{\infty}_x\big[0,\widetilde{\tau}_{\varepsilon^{1/2}n}\big] \notconn
        \mathcal{T}^{\mathrm{I}}_0[0,n^4]
         \right) \leq C \,\left(
        \mathbf{1}_{\left\{t_0^{\mathrm{I}}\geq \frac12n^4\right\}}
        +\mathbf{1}_{\{|X|>\varepsilon n\}} +M_{n,\varepsilon} +D_{n,\varepsilon}
    \right)\,,
\end{equation}
where we have defined
\begin{equation*}
\begin{split}
    M_{n,\varepsilon}:= \sup_{3\varepsilon n\leq|z|\leq6\varepsilon n}
    \widetilde{\mathbf{P}}\left(
        \widetilde{\mathcal{F}}^{\infty}_z\big[0,\widetilde{\tau}_{\varepsilon^{1/2}n/2}\big]\notconn\mathcal{T}^{\infty}_0\left[1,\tfrac12n^4\right]  \right)
\end{split}
\end{equation*}
and
\begin{equation*}
\begin{split}
    D_{n,\varepsilon}:=
    \sum_{y\in\mathbb{Z}^d}
    h_{4 \varepsilon   n }(0,y)
    \widetilde{\mathbf{P}}\left(\widetilde{\mathcal{F}}^{\infty}_y\left[0,\widetilde{\tau}_{\varepsilon^{1/2}n}\right]\longleftrightarrow\left\{V(\phi_i)+X:i\geq1\right\} \right).
\end{split}
\end{equation*}

We first control $M_{n,\varepsilon}$. 
If
$\ell_{\varepsilon^{1/2}n/2}\leq \tfrac12n^4$, then
\begin{equation*}
    \mathcal{T}^{\infty}_0\big[1,\ell_{\varepsilon^{1/2}n/2}\big]
    \subseteq
    \mathcal{T}^{\infty}_0\left[1,\tfrac12n^4\right].
\end{equation*}
Moreover, the only difference between
$\mathcal{T}^{\infty}_0[0,\ell_{\varepsilon^{1/2}n/2}]$ and
$\mathcal{T}^{\infty}_0[1,\ell_{\varepsilon^{1/2}n/2}]$ is the root. Therefore,
\begin{equation}
\label{invariant-main-term}
\begin{split}
    M_{n,\varepsilon}
    &\leq
    \mathbf{1}_{\left\{\ell_{\varepsilon^{1/2}n/2}>\frac12n^4\right\}}
    +Q_{n,\varepsilon} +C'(\varepsilon n)^{4-d},
\end{split}
\end{equation}
where
\begin{equation*}
\begin{split}
    Q_{n,\varepsilon}:=
    \sup_{|z|\leq 6\varepsilon n}
    \widetilde{\mathbf{P}}\left(\widetilde{\mathcal{F}}^{\infty}_z
        [0,\widetilde{\tau}_{\varepsilon^{1/2}n/2}]\notconn\mathcal{T}^{\infty}_0[0,\ell_{\varepsilon^{1/2}n/2}]\right)\,,
\end{split}
\end{equation*}
and where we have also used that
\begin{equation*}
    \widetilde{\mathbf{P}}\big(
        \widetilde{\mathcal{T}}^{\infty}_z\longleftrightarrow\{0\}\big)
    \leq \frac{C'}{(1+|z|)^{d-4}} \leq
    C'(\varepsilon n)^{4-d}.
\end{equation*}

Now, similarly to~\eqref{fixed-target-exit} we have that 
\begin{equation}
\label{invariant-target-exit}
    \limsup_{n\to\infty}
    \mathbf{P}^{\mathrm{I}}\left(\ell_{\varepsilon^{1/2}n/2}>\tfrac12n^4
    \right)\leq c_3
    \exp\left(  -\frac{c_4}{\varepsilon^{1/2}}\right).
\end{equation}
Also, noting that $6\varepsilon n = 12\varepsilon^{1/2} \cdot \varepsilon^{1/2}n/2 $, we can apply Lemma~\ref{lemma4-decay} with $\varepsilon^{1/2}n/2$ in place of $n$ and with
$12\varepsilon^{1/2}$ in place of $\varepsilon$.
It follows that
\begin{equation}
\label{invariant-random-time-application}
\begin{split}
    \limsup_{n\to\infty}
    \mathbf{P}^{\mathrm{I}}\Big(Q_{n,\varepsilon} >\big( 12\varepsilon^{1/2}\big)^{q_0}
    \Big)&<
    \big(12\varepsilon^{1/2}\big)^{p_0}\leq \varepsilon^{p+1}
\end{split}
\end{equation}
for all sufficiently small $\varepsilon$.

It remains to control $D_{n,\varepsilon}$. Enlarging the stopped
forest to the entire infinite branching random walk gives
\begin{equation*}
    \widetilde{\mathbf{P}}\left(
        \widetilde{\mathcal{F}}^{\infty}_y\left[0,\widetilde{\tau}_{\varepsilon^{1/2}n}\right] \longleftrightarrow
        \left\{V(\phi_i)+X:i\geq1
        \right\}
    \right) \leq C\sum_{i=1}^{\infty}
    g_{d-4}\left(V(\phi_i)+X-y\right).
\end{equation*}
Under the coupling, the process
$(V(\phi_i)+X)_{i\geq1}$ has the law of the spatial random walk
along the spine, shifted by one step. Hence, by a standard
convolution estimate for Green kernels,
\begin{equation*}
    \mathbf{E}^{\mathrm{I}}\bigg[
        \sum_{i=1}^{\infty}
        g_{d-4}\left( V(\phi_i)+X-y\right) \bigg]
    \leq c \sum_{z\in\mathbb{Z}^d}
    g(z) g_{d-4}(z-y) 
    \leq
    \frac{c'}{(1+|y|)^{d-6}}.
\end{equation*}

Since $d=7$ and $|y|\geq 4\varepsilon n$ whenever $h_{4 \varepsilon n}(0,y)>0$, we obtain
$\mathbf{E}^{\mathrm{I}}
    \left[ D_{n,\varepsilon}\right]
    \leq
    \frac{c'}{1+4\varepsilon n}$.
Consequently, for every fixed $\varepsilon>0$ and every $a>0$,
\begin{equation}
\label{invariant-spine-error}
    \lim_{n\to\infty}
    \mathbf{P}^{\mathrm{I}}\left(
        D_{n,\varepsilon}>a\right)= 0.
\end{equation}

Additionally, since $t_0^{\mathrm{I}}<\infty$ almost surely and $X$ has finite
support,
\begin{equation*}
\begin{split}
    \lim_{n\to\infty}
    \mathbf{P}^{\mathrm{I}}\big(
        t_0^{\mathrm{I}}\geq \tfrac12n^4
        \ \text{or}\
        |X|>\varepsilon n
    \big)  =0.
\end{split}
\end{equation*}

Finally, since $q=q_0/4$, for every sufficiently small
$\varepsilon$,
$(12\varepsilon^{1/2})^{q_0}
\leq \frac{\varepsilon^q}{8C}$.
Combining
\eqref{invariant-fixed-reduction},
\eqref{invariant-main-decomposition} together with 
\eqref{invariant-main-term},
\eqref{invariant-target-exit},
\eqref{invariant-random-time-application}, and
\eqref{invariant-spine-error}, we obtain
\begin{equation*}
    \limsup_{n\to\infty}
    \mathbf{P}^{\mathrm{I}}\bigg(
        \sup_{|x|<\varepsilon n}
        \widetilde{\mathbf{P}}\left(
            \widetilde{E}_{n,\varepsilon},
            \,\widetilde{\mathcal{T}}^{\infty}_x[0,n^4]\notconn\mathcal{T}^{\mathrm{I}}_0[0,n^4]\right)>\varepsilon^q   \bigg) \leq  c_3 \exp\left( -\frac{c_4}{\varepsilon^{1/2}}\right)
    + \varepsilon^{p+1}.
\end{equation*}
The right-hand side is smaller than $\varepsilon^p$ for every
sufficiently small $\varepsilon$. This proves the lemma.
\end{proof}

\begin{remark}
\label{invariant-dimension-remark}
The restriction to $d=7$ can be understood by noting that the main difference between $\mathcal{T}^\infty$ and $\mathcal{T}^\mathrm{I}$ is the presence of the spine. Indeed, a branching random walk avoiding $\mathcal{T}^\mathrm{I}$ either avoids the spine as well (hence avoids $\mathcal{T}^\infty$), or intersects the spine. And since the spine is a random walk, the probability of hitting it is bounded from above by a constant times 
\begin{equation*}
    \sum_{z\in\mathbb{Z}^d}
    g(z)g_{d-4}(z-y).
\end{equation*}
This quantity decays at infinity only when $d>6$. 
\end{remark}

\subsection{Proof of Theorem~\ref{maininfty}}
\label{Proof_of_thm2}

We first establish the following polynomial decay estimate, which is the analogue of Theorem~\ref{maininfty} for the invariant tree. Namely, we show
that, for $d\in\{5,6,7\}$ and $\rho>1$, for any $p>0$, there exists $q>0$ such that, for every sufficiently
small $\varepsilon>0$,
\begin{equation}
\label{maininftyinv}
\begin{split}
    \limsup_{n\to\infty}
    \mathbf{P}^{\mathrm{I}}\bigg(
        \sup_{ d\left( y,\mathcal{T}^{\mathrm{I}}_0[0,n]\right) \leq\varepsilon n^{1/4}
        } \widetilde{\mathbf{P}}\left(\widetilde{\mathcal{T}}^{\infty}_y[0,n]
            \notconn\mathcal{T}^{\mathrm{I}}_0[0,\rho n] \right)> \varepsilon^q\bigg)\leq \varepsilon^p.
\end{split}
\end{equation}
We first consider dimension $d=7$. The proof follows the
localization strategy used in the proof of Theorem~4.1 in
\cite{baihu}.

Fix $r>4$ such that the jump distribution has a finite
$r$-th moment, and choose $0<\xi<\frac{1}{4}-\frac{1}{r}$.
Under our finite-support assumption, $q$ may be chosen arbitrarily
large. 
Set
\begin{equation*}
    \lambda_\varepsilon:=\varepsilon^{1/\xi}.
\end{equation*}

We introduce the event
\begin{equation*}
\begin{split}
    B_{n,\varepsilon}:=\bigg\{ \max_{0\leq k\leq 1/\lambda_\varepsilon}\max_{0\leq j\leq\lambda_\varepsilon n}\left| V^{\mathrm{I}}\left( v_{j+k\lambda_\varepsilon n}
            \right) -V^{\mathrm{I}}
            \left( v_{k\lambda_\varepsilon n}
            \right)\right| \geq \varepsilon n^{1/4} \bigg\},
\end{split}
\end{equation*}
 By
Equation~(4.11) in \cite{baihu}, there exist constants $a>0$ and
$C>0$ such that
\begin{equation}
\label{jump}
    \mathbf{P}^{\mathrm{I}}
    \left( B_{n,\varepsilon} \right)\leq C\varepsilon^{a/\xi}.
\end{equation}

On $B_{n,\varepsilon}^{c}$, every point $y$ satisfying $d\left(y,\mathcal{T}^{\mathrm{I}}_0[0,n]\right)\leq \varepsilon n^{1/4} $
is such that, for some
$0\leq k\leq1/\lambda_\varepsilon$,
\begin{equation}
\label{localization}
    \left|y- V^{\mathrm{I}} \left( v_{k\lambda_\varepsilon n}\right)
 \right|\leq 2\varepsilon n^{1/4}.
\end{equation}
Since $\rho>1$, we retain, after every localization point, a target
piece of length $
    \frac{\rho-1}{2}\,n$.
Indeed, for every $k\lambda_\varepsilon n\leq n$,
\begin{equation*}
    k\lambda_\varepsilon n+\frac{\rho-1}{2}\,n\leq \frac{\rho+1}{2}\,n <\rho n.
\end{equation*}
Thus all these target pieces are contained in
$\mathcal{T}^{\mathrm{I}}_0[0,\rho n]$.
Let $c_\rho:=\min\{1,\frac{\rho-1}{2}\}^{1/4}$.
Define
\begin{equation*}
    Z_{n,\varepsilon} :=\sup_{ d\left(
            y,\mathcal{T}^{\mathrm{I}}_0[0,n] \right)\leq   \varepsilon n^{1/4}}\widetilde{\mathbf{P}}\left(\widetilde E_{c_\rho n^{1/4},2\varepsilon/c_\rho}, \,\widetilde{\mathcal{T}}^{\infty}_y[0,n] \notconn\mathcal{T}^{\mathrm{I}}_0[0,\rho n]\right).
\end{equation*}
It follows from \eqref{localization} that, on
$B_{n,\varepsilon}^{c}$, $Z_{n,\varepsilon}$ is bounded by
\begin{equation*}
    \max_{0\leq k\leq1/\lambda_\varepsilon}
    \sup_{|x|\leq2\varepsilon n^{1/4}}
    \widetilde{\mathbf{P}}\bigg(
        \widetilde E_{c_\rho n^{1/4},
2\varepsilon/c_\rho},
        \,\widetilde{\mathcal{T}}^{\infty}_x[0,n]
        \notconn
        \left(\mathcal{T}^{\mathrm{I}}_0
            \big[ k\lambda_\varepsilon n,k\lambda_\varepsilon n+ \tfrac{\rho-1}{2}n\big] - V^{\mathrm{I}}
            \left( v_{k\lambda_\varepsilon n}\right) \right)\bigg).
\end{equation*}

By the stationary increment property
\eqref{invariant-stationarity},
\begin{equation*}
    \mathcal{T}^{\mathrm{I}}_0
    \big[k\lambda_\varepsilon n, k\lambda_\varepsilon n + \tfrac{\rho-1}{2}n \big]-V^{\mathrm{I}}
    \left(v_{k\lambda_\varepsilon n}
    \right)
    \overset{\mathrm{law}}{=}
    \mathcal{T}^{\mathrm{I}}_0
    \big[ 0, \tfrac{\rho-1}{2}n \big].
\end{equation*}
Fix $P>p+1/\xi$ and choose $P'>P$.
Applying Lemma~\ref{decaytreeinv} with
$2\varepsilon/c_\rho$ in place of
$\varepsilon$ and $c_\rho^4 n$ in place
of $n$, and using a union bound,
we obtain, for some $q_0>0$,
\begin{equation*}
\limsup_{n \to \infty}\mathbf{P}^{\mathrm I}\left(
B_{n,\varepsilon}^{c},
Z_{n,\varepsilon}>
(2\varepsilon/c_\rho)^{q_0}
\right)\leq \Big(1+\frac{1}{\lambda_\varepsilon}\Big)
(2\varepsilon/c_\rho)^{P'}.
\end{equation*}
Since $c_\rho>0$ is fixed, choosing
$0<q<q_0$ yields, for all
sufficiently small $\varepsilon$,
\begin{equation}
\label{rateundergoodeventsforinvarianttree}
\begin{split}
&
\limsup_{n \to \infty}\mathbf{P}^{\mathrm I}\left(
B_{n,\varepsilon}^{c},
Z_{n,\varepsilon}>(2\varepsilon)^q
\right)\leq
\Big(1+\frac{1}{\lambda_\varepsilon}\Big)
(2\varepsilon)^P.
\end{split}
\end{equation}

Moreover, $ \widetilde E_{c_\rho n^{1/4},2\varepsilon/c_\rho}$ does not depend on $y$, then
\begin{equation}
\label{remove-En-main-proof}
    \sup_{ d\left( y,\mathcal{T}^{\mathrm{I}}_0[0,n] \right)\leq \varepsilon n^{1/4} }
    \widetilde{\mathbf{P}}\left(\widetilde{\mathcal{T}}^{\infty}_y[0,n]\notconn\mathcal{T}^{\mathrm{I}}_0[0,\rho n]\right)
    \leq Z_{n,\varepsilon}+\widetilde{\mathbf{P}}\big(\widetilde E_{c_\rho n^{1/4},2\varepsilon/c_\rho}^c
    \big).
\end{equation}
Equation \eqref{event_En} gives
\begin{equation}
\label{baran-main-proof}
    \limsup_{n\to\infty}
    \widetilde{\mathbf{P}}\left(
         \widetilde E_{c_\rho n^{1/4},2\varepsilon/c_\rho}^c \right)
    \leq C_\rho\, \varepsilon^{1/8}
\end{equation}

Combining \eqref{remove-En-main-proof} with
\eqref{baran-main-proof}, we may choose
$0<q'<\min\{q,1/8\}$ such that,
for every sufficiently small $\varepsilon>0$
and all sufficiently large $n$,
\begin{equation*}
    (2\varepsilon)^q+
\widetilde{\mathbf P}\big(
\widetilde E_{c_\rho n^{1/4},
2\varepsilon/c_\rho}^{c}
\big)
\leq\varepsilon^{q'}.
\end{equation*}
Consequently, by \eqref{jump} and
\eqref{rateundergoodeventsforinvarianttree},
\begin{equation*}
\begin{split}
\limsup_{n\to\infty}
\mathbf P^{\mathrm I}& \bigg(
\sup_{d(y,\mathcal T_0^{\mathrm I}[0,n])
\leq\varepsilon n^{1/4}}
\widetilde{\mathbf P}\left(
\widetilde{\mathcal T}_y^\infty[0,n]
\notconn
\mathcal T_0^{\mathrm I}[0,\rho n]
\right)>\varepsilon^{q'}
\bigg)\\
&\quad\leq
C\varepsilon^{a/\xi}
+\left(1+\varepsilon^{-1/\xi}\right)
(2\varepsilon)^P\leq C'\varepsilon^{p_0},
\end{split}
\end{equation*}
where $p_0=\min\{\frac a\xi,\,P-\frac1\xi\}>0.$
Taking $\varepsilon$ sufficiently small gives
\eqref{maininftyinv} in dimension $d=7$.

\smallskip
We obtain the result in dimensions $d=5$ and $d=6$ by projection.
Consider
\begin{equation*}
    \pi_6(x_1,\ldots,x_7):=
    (x_1,\ldots,x_5,x_6+x_7)
\end{equation*}
and
\begin{equation*}
    \pi_5(x_1,\ldots,x_7):=
    (x_1,\ldots,x_4,x_5+x_6+x_7).
\end{equation*}
The seven-dimensional jump distributions may be chosen so that
their images under $\pi_d$ are the prescribed jump distributions
in dimension $d$.
Consequently, \eqref{maininftyinv} in dimension $7$ implies the
same result in dimensions $5$ and $6$.


\begin{proof}[Proof of Theorem \ref{maininfty}]
Fix $p>0$. It remains to transfer the result from
$\mathcal{T}^{\mathrm{I}}$ to $\mathcal{T}^{\infty}$. To this end, we use the
coupling of Lemma~4.3 in \cite{baihu}.

Fix $\delta>0$ sufficiently small that $(1-\delta)\rho>1$.
Let $t_0^{\mathrm{I}}$ denote the number of non-root vertices in
the critical Galton-Watson tree attached to $\phi_0$.
Conditionally on $\{t_0^{\mathrm{I}}=0\}$, Equation~(4.14) in \cite{baihu}, applied with $\rho n$
in place of $n$, gives, with probability tending to one, as $n \to \infty$,
\begin{equation}
\label{target-comparison}
    \mathcal{T}^{\mathrm{I}}_0
    [1,(1-\delta)\rho n]
    \subseteq
    \mathcal{T}^{\infty}_0[0,\rho n]+X,
\end{equation}
where $X$ is a random variable with distribution $\theta$.
Consequently, on this event, for every $y\in\mathbb Z^d$,
\begin{equation}\label{coupling-nonintersection}
\begin{split}
    &
    \widetilde{\mathbf{P}}\left(
        \widetilde{\mathcal{T}}^{\infty}_y[0,n] \notconn
        \mathcal{T}^{\infty}_0[0,\rho n]
        \right)\leq\widetilde{\mathbf{P}}\left(\widetilde{\mathcal{T}}^{\infty}_{y+X}[0,n]\notconn\mathcal{T}^{\mathrm{I}}_0 [1,(1-\delta)\rho n]  \right).
\end{split}
\end{equation}

We now compare the sets of starting points. By Equations (4.13)
and (4.17) in \cite{baihu}, with conditional probability tending to one as $n \to \infty$,
\begin{equation}
\label{initial-comparison}
    \mathcal{T}^{\infty}_0[0,n]+X
    \subseteq 
    \big\{ z\in \mathbb{Z}^d, d(z,\mathcal{T}^{\mathrm{I}}_0[1,n])\leq \varepsilon n^{1/4} \big\}
\end{equation}
Thus, on this event, if
$d\left(y,\mathcal{T}^{\infty}_0[0,n]\right)\leq\varepsilon n^{1/4}$,
then
\begin{equation}\label{coupling-startingpoint}
    d\left(y+X,\mathcal{T}^{\mathrm{I}}_0[1,n]\right)  \leq
    2\varepsilon n^{1/4}.
\end{equation}

Let $G_{n,\varepsilon}$ denote the event on
which \eqref{initial-comparison} and
\eqref{target-comparison} both hold.
For every fixed $\varepsilon>0$,
the coupling gives
\begin{equation*}
    \lim_{n\to\infty}
\mathbf P^{\mathrm{I}}(G_{n,\varepsilon}^c \mid t_0^{\mathrm{I}}=0)=0.
\end{equation*}
Combining the two comparisons~\eqref{coupling-startingpoint} and \eqref{coupling-nonintersection}, we obtain that, on $G_{n,\varepsilon}$,
\begin{equation*}
    \begin{split}
        \sup_{d(y,\mathcal T_0^\infty[0,n])
\leq\varepsilon n^{1/4}}
\widetilde{\mathbf P}&\Big(
\widetilde{\mathcal T}_y^\infty[0,n]
\notconn
\mathcal T_0^\infty[0,\rho n]
\Big) \\
& \leq \sup_{d(z,\mathcal T_0^{\mathrm{I}}[1,n])
\leq 2\varepsilon n^{1/4}}
\widetilde{\mathbf P}\left(
\widetilde{\mathcal T}_z^\infty[0,n]
\notconn
\mathcal T_0^{\mathrm{I}}[1, (1-\delta)\rho n]
\right).
    \end{split}
\end{equation*}

We can now apply the invariant tree estimate \eqref{maininftyinv} with $(1-\delta)\rho$ in place of $\rho$. Consequently, for any $p_0>p$, there exists $q_0>0$ such that
\begin{equation*}
    \begin{split}
        \limsup_{n\to\infty}
\mathbf P^\mathrm{I}\bigg(
\sup_{d(z,\mathcal T_0^{\mathrm{I}}[1,n])
\leq 2\varepsilon n^{1/4}}
\widetilde{\mathbf P}\left(
\widetilde{\mathcal T}_z^\infty[0,n]
\notconn
\mathcal T_0^{\mathrm{I}}[1,(1-\delta)\rho n]
\right)>
(2\varepsilon)^{q_0}
\bigg)
\leq (2\varepsilon)^{p_0}.
    \end{split}
\end{equation*}
Since $\mathbf P^{\mathrm{I}}\big(t_0^\mathrm{I}=0\big)=\mu(0)$, we obtain
\begin{equation*}
\limsup_{n\to\infty}
\mathbf P\bigg(
\sup_{d(y,\mathcal T_0^\infty[0,n])
\leq\varepsilon n^{1/4}}
\widetilde{\mathbf P}\left(
\widetilde{\mathcal T}_y^\infty[0,n]
\notconn
\mathcal T_0^\infty[0,\rho n]
\right)>
(2\varepsilon)^{q_0}
\bigg)
\leq
\frac{1}{\mu(0)}
(2\varepsilon)^{p_0}\,.
\end{equation*}

Choosing $0<q<q_0$, and taking $\varepsilon$
sufficiently small, gives
\begin{equation*}
\limsup_{n\to\infty}\mathbf P\bigg(\sup_{d(y,\mathcal T_0^\infty[0,n])\leq\varepsilon n^{1/4}}
\widetilde{\mathbf P}\left(\widetilde{\mathcal T}_y^\infty[0,n]\notconn\mathcal T_0^\infty[0,\rho n]
\right)>\varepsilon^q\bigg)\leq\varepsilon^p.
\end{equation*}
This proves the first assertion of
Theorem~\ref{maininfty}.

Finally, 
\begin{equation*}
\begin{split}
\limsup_{n\to\infty}
\mathbf E\bigg[\sup_{d(y,\mathcal T_0^\infty[0,n])
\leq\varepsilon n^{1/4}}
\widetilde{\mathbf P}\left(
\widetilde{\mathcal T}_y^\infty[0,n]\notconn
\mathcal T_0^\infty[0,\rho n]\right)\bigg]
&\leq\varepsilon^q+\varepsilon^p
\leq2\varepsilon^\beta,
\end{split}
\end{equation*}
where $\beta=\min\{q,p\}>0$.
This proves the second assertion and
completes the proof.
\end{proof}

\paragraph{Acknowledgments.} The author would like to thank Quentin Berger for his thorough reading of the manuscript and his valuable suggestions, as well as Amine Asselah and Yueyun Hu for their helpful guidance and discussions throughout this work.

\paragraph{A.I. use.} All ideas and results presented here were found and written without the use of AI.
\bibliographystyle{plain}
\bibliography{references}
\end{document}